%% file: Mean_Value_Problems_Two_Critical_Points.tex
\input{pre}

\title[Mean value problems with two critical points]{The mean value problems of Smale and Dubinin--Sugawa for polynomials with two critical points}
\author{Patrick Lawless}
\address{Severna Park, MD, USA}
\email{plawless@alumni.nd.edu}
\date{December 27, 2026}
\hypersetup{pdftitle={The mean value problems of Smale and of Dubinin-Sugawa for polynomials with two critical points},pdfauthor={Patrick Lawless}}
\subjclass[2020]{Primary 30C10, 30C15; Secondary 26C10, 42A38, 65G30}
\keywords{Smale's mean value problem; dual mean value conjecture; critical points; critical values; beta integral; P\'olya criterion; interval arithmetic}
\begin{document}
\begin{abstract}
For polynomials with exactly two distinct critical points, we prove the dual mean value conjecture of Dubinin--Sugawa and Ng in every degree and determine the sharp constant in Smale's mean value problem. This result settles the dual conjecture for the simplest class in which critical points interact, by a computation-free proof. For this class, only the uniform Smale bound $\frac23$ of Hinkkanen and Kayumov was known. If the critical points are $0$ and $1$, with multiplicities $m$ and $k$, then at every noncritical base point $\lambda$, the critical point $0$ satisfies the conjectured inequality when $\operatorname{Re}\lambda\le m/(m+k)$, and the critical point $1$ does so when $\operatorname{Re}\lambda\ge m/(m+k)$. The proof writes one critical quotient as $(1-\E z^L)/(1-z)$ where $L$ is a random integer with an explicit distribution. A quantitative form, with the sharp constant $\sqrt2-1$, follows from one exact computation. Via the Grace--Walsh--Szeg\H{o} theorem, the result gives a half-plane criterion for any polynomial. For real critical points, the theorem suggests an inflection-strip rule, which we prove in degrees up to $9$ and in several infinite families. We also prove that the Taylor sections of $e^z$ satisfy $|k!\,T_k(z)|>|z|^k$ for $\operatorname{Re}z\ge k-\sqrt k$. Exact P\'olya certificates give real-part rules for multiplicities up to $39$. Near coalescence, effective rigidity holds for arbitrary configurations. On Smale's side, the extremal base point, where the smaller Smale ratio is largest, lies on the segment joining the critical points. The sharp constant is attained when one critical point is simple. This constant equals $K_n=(1+nq_n)/(n(n-1)q_n)$, with $q_n$ the positive root of $(1+q)^n=1+(n+1)q+nq^2$. The constants $K_n$ decrease strictly to $\frac12$. With three critical points, Smale's constant is at least $\frac23+\frac{47}{240n}$ for large $n$.
\end{abstract}
\maketitle

\section{Introduction}

Let $P$ be a complex polynomial of degree $n\ge2$ and let $a$ be a point with $P'(a)\ne0$. For a critical point $c$ of $P$, consider the normalized secant slope
\[
\frac{|P(c)-P(a)|}{|c-a|\,|P'(a)|}.
\]
Smale \cite{Smale} proved that some critical point makes this ratio at most $4$:
\begin{equation}\label{eq:smale}
\frac{|P(c)-P(a)|}{|c-a|}\ \le\ K\,|P'(a)|\qquad(K=4),
\end{equation}
and proposed the stronger bounds $1$ and $(n-1)/n$. The dual problem asks for a lower bound.

\begin{conjecture}[Dual mean value conjecture; Dubinin--Sugawa \cite{DS}, and independently Ng, ca.\ 2007, see \cite{NgZhang}]\label{conj:dual}
For every noncritical point $a$ there is a critical point $c$ of $P$ with
\begin{equation}\label{eq:dual}
|P(c)-P(a)|\ \ge\ \frac{|c-a|\,|P'(a)|}{n}.
\end{equation}
Equality holds when all critical points coincide.
\end{conjecture}
We say that a critical point $c$ \emph{serves} at the base point $a$ if $c$ satisfies \eqref{eq:dual}.

\emph{Status.} Smale's conjecture was proved for $n\le4$ by Tischler \cite{Tischler}, checked numerically for further small degrees \cite{SendovMarinov}, and improved for special classes: to $2$ for odd polynomials with nonzero linear term \cite{Ng2003}, and to $\frac23$ when all critical points lie on the union of two rays from the base point \cite[Theorem~1.2]{HinkkanenKayumov}. In 2026 the constant $1$ was disproved \cite{AdamczewskiColbrook}, and an AI-assisted preprint reported that the sharp uniform constant is $4$ \cite{GoelM}; see also \cite{JatarNg2,JatarNg}. For the dual conjecture, Dubinin and Sugawa proved the bound $1/(n4^n)$ \cite{DS}, which Dubinin improved to order $1/n^2$ \cite{Dubinin2010}. The sharp bound is known for $n\le7$; the cases $n=5,6,7$ are due to Hinkkanen, Kayumov, and Khammatova \cite{HKK6,HKK7}. Tang proved the conjecture for odd polynomials with nonzero linear term, at the base point $0$ \cite{Tang}. In 2026, preprints reported proofs for degrees $8$--$10$ \cite{Besevic8,Besevic9,Besevic10} and for all sufficiently large degrees, with a threshold that is not effective \cite{Goel}. On December 19, 2026, a preprint of more than three hundred pages claimed a proof of the full dual conjecture \cite{ZhangDual}. We have not verified that preprint. Our proof for two critical points is independent of the preprint, short, and elementary.

\emph{This paper.} We study both problems for polynomials with exactly two distinct critical points, the simplest class in which critical points interact. For this class we settle the dual conjecture in every degree, with a half-plane rule for which critical point serves and a proof that uses no computation. We also determine the sharp Smale constant in every degree; for this class only the uniform bound $\frac23$ of Hinkkanen and Kayumov was known. The two problems are two sides of one structure (Section~\ref{sec:reform}). The same two normalized quotients $X=nA$ and $Y=nB$ appear in both: the dual conjecture asks that $\max(|X|,|Y|)\ge1$, and Smale's problem asks how large $\min(|A|,|B|)$ can be. The quotients are polynomials with falling-factorial coefficients, linked by one beta-integral identity. Near coalescence that identity gives $X=(1-w)Y+O(w^n)$, which explains why the two quotients compete there. On Smale's side, the identity gives an explicit formula for the sharp constant.

\emph{Results on the dual problem (Part~I).}
\begin{enumerate}
\item The dual conjecture, strictly, for every polynomial with two distinct critical points, with the barycentric rule: the critical point of multiplicity $m$ at $0$ serves for $\operatorname{Re}\lambda\le m/N$ and the other for $\operatorname{Re}\lambda\ge m/N$ (Theorem~\ref{thm:full}). The proof reduces the conjecture to one vertical line (Theorem~\ref{thm:line}) and writes $X=(1-\E z^L)/(1-z)$ for an explicit probability law of $L$. A quantitative form, $|X|\ge|1+(\sqrt2-1)\frac k{N(1-\lambda)}|$ and hence $|X|^2\ge1+\frac{k^2}{N^2|1-\lambda|^2}$ on that half-plane, holds with the best possible constant $\sqrt2-1$ (Theorem~\ref{thm:sharp}); its proof adds one exact computation. A reader who wants only this theorem needs Sections~\ref{sec:reform} and \ref{sec:full}: its proof uses none of the certificates of Sections~\ref{sec:k1}--\ref{sec:fpolya}.
\item Sharp, effective local rigidity for every pair of multiplicities $(m,k)$ (Theorem~\ref{thm:local}).
\item A reduction of the conjecture, for each $(m,k)$, to the inequality $\operatorname{Re}Y>1$ on the curve $|X|=1$ (Theorem~\ref{thm:reduction}).
\item For arbitrary polynomials, a critical point $\zeta$ of multiplicity $m$ serves at $a$ whenever $\operatorname{Re}\big((a-\zeta)/(\zeta'-\zeta)\big)\le m/N$ for every other critical point $\zeta'$, and more generally whenever the points $(\zeta'-a)/(\zeta'-\zeta)$ fit in a disk that avoids an exceptional set given by the two-point quotient (Theorem~\ref{thm:walsh}). The optimal half-plane is found exactly when three other copies are present (Proposition~\ref{prop:sigma}). In general, the optimal threshold exceeds $m/N$ by at least $1/(3N(s+1))$, with $s=N-m$, and for $s\ge4$, the threshold is reached at a point of contact at finite height (Proposition~\ref{prop:sigma2}). For $P'=1-z^7$ the criterion fails at the base point $0$ for every critical point, although all of them serve there (Example~\ref{ex:heptagon}). For real critical points we propose that each serves on the strip between the neighboring zeros of $P''$ (Conjecture~\ref{conj:strip}). We reduce this rule to the boundary lines and prove the rule for degree $n\le9$, for three sites with $n\le46$, and for assigned multiplicity at least $N-4$ (Theorems~\ref{thm:stripred} and \ref{thm:strippartial}).
\item For $k=1,2,3$, direct proofs in every degree through the real part of $Y$, with sharper half-plane rules (Theorems~\ref{thm:k1}, \ref{thm:k2}, and \ref{thm:k3}).
\item A finite-degree P\'olya criterion from the Laplace representation of the quotients (Theorem~\ref{thm:fpolya}), and real-part rules for every $k\le39$, every $m$, and every degree (Theorems~\ref{thm:k10}, \ref{thm:k16}, \ref{thm:kK}, and \ref{thm:kall}). These real-part rules give a thin exceptional strip for all multiplicities (Corollary~\ref{cor:strip}).
\item A second-order expansion near coalescence for arbitrary critical configurations, with an explicit remainder uniform in the degree (Theorems~\ref{thm:general} and \ref{thm:effective}): noncollinear configurations are rigid to first order, and among collinear ones two critical points attain the smallest ratio of the second-order constant to the variance of the configuration.
\item The large-degree mechanism for every fixed $k$ (Proposition~\ref{prop:polya}), and the needed containment for every $k$: $|k!\,T_k(z)|>|z|^k$ for $\operatorname{Re}z\ge k-\sqrt k$, where $T_k$ is the Taylor section of $e^z$ (Theorem~\ref{thm:limcontain}). The width of the remaining margin is explained heuristically by the zeros of the complementary error function (Remark~\ref{rem:erfc}).
\end{enumerate}

\emph{Results on Smale's problem (Part~II).}
\begin{enumerate}
\item The segment principle: for each $(m,k)$ the sharp constant $K(m,k)$ is attained exactly at one point of the segment joining the critical points, and this constant is the crossing value of two monotone factorial-fraction polynomials (Theorem~\ref{thm:segment}).
\item The closed form of $K_n=K(1,n-2)$, with two-sided bounds of order $\frac12+\frac1{3n}$ (Theorem~\ref{thm:simple}).
\item The fact that $K_n$ is the maximum over all splits in every degree, with a computation-free proof (Theorem~\ref{thm:all}).
\item The strict decrease of $K_n$ (Theorem~\ref{thm:mono}), and the sharp constants for this class: $(11+\sqrt{13})/24$ for $n\ge4$, attained only for $n=4$, and $K_n\to\frac12$ (Corollary~\ref{cor:smale}). The uniform bound $\frac23$ is due to Hinkkanen and Kayumov \cite{HinkkanenKayumov}.
\item For $p$ distinct critical points, Smale's constant is at least the sharp constant $M_p$ of degree $p$ in every degree (Theorem~\ref{thm:Sp}). For $p=3$, this constant is at least $\frac23+\frac{47}{240n}+\frac{98719}{537600n^2}+O(n^{-3})$ (Theorem~\ref{thm:S3}), which is consistent with the numerical values, and numerically, the constant decreases to $\frac23$ (Conjecture~\ref{conj:Sp}).
\item The balanced regime: $K(m,m)=4^mm!^2/(2m+1)!$, and, when $k/(m+k)\to\mu\in(0,1)$, $K(m,k)$ is asymptotic to an explicit multiple of $(m+k)^{-1/2}$ involving the normal quantile of $\mu$ (Proposition~\ref{prop:balanced}).
\end{enumerate}
On the novelty of Part~II: for any polynomial with two critical points and any base point, the critical points lie on two rays from the base point, so the uniform bound $\frac23$ of Corollary~\ref{cor:smale}(i), and with it (iii), is a special case of \cite[Theorem~1.2]{HinkkanenKayumov}. What is new is the segment principle and the crossing formula, the exact constant $K(m,k)$ for every split, the closed form and strict decrease of $K_n$ to $\frac12$, the sharp constant $K_4$ for $n\ge4$, the bound $K(m,k)<\frac12$ for $m,k\ge2$ and $n\ge6$ (note $K(2,2)=\frac8{15}$), the fixed-$m$ and balanced asymptotics, and the results for three critical points. The coefficients are ratios of falling factorials, and the key identity is the beta integral. These ratios form the factorial-fraction structure that governs the root dynamics of repeated integration in \cite{ARD}.

\section{The shared framework}\label{sec:reform}

By an affine change of variable we place the critical points at $0$ (multiplicity $m\ge1$) and $1$ (multiplicity $k\ge1$), so that $P'=C\,f$ with $f(v)=v^m(1-v)^k$, $n=m+k+1$, and $N=n-1$. Write $\lambda\notin\{0,1\}$ for the base point $a$ in these coordinates, and put
\[
A=\frac{P(\lambda)-P(0)}{\lambda P'(\lambda)},\qquad B=\frac{P(1)-P(\lambda)}{(1-\lambda)P'(\lambda)},\qquad X=nA,\qquad Y=nB .
\]
Then $|A|$ and $|B|$ are the normalized secant slopes to the two critical points. The dual conjecture for this $P$ and base point says $\max(|X|,|Y|)\ge1$, and Smale's inequality \eqref{eq:smale} says $\mathcal S:=\min(|A|,|B|)\le K$.

\begin{theorem}[The two quotients]\label{thm:reform}
Let $w=1/\lambda$, $w'=w/(w-1)=1/(1-\lambda)$, and $p_\ell(w)=\sum_{j=0}^{\ell}\binom{\ell}{j}\binom{N}{j}^{-1}w^j$. Then
\begin{equation}\label{eq:AB}
A=\int_0^1t^m\big(t+(1-t)w'\big)^kdt,\qquad B=\int_0^1s^k\big(s+(1-s)w\big)^mds,
\end{equation}
\begin{equation}\label{eq:XY}
X=p_k(w'),\qquad Y=p_m(w),
\end{equation}
and the beta integral gives the two equivalent identities
\begin{equation}\label{eq:beta0}
\lambda f(\lambda)\,A+(1-\lambda)f(\lambda)\,B=\beta_0:=\int_0^1f=\frac{m!\,k!}{n!},
\end{equation}
\begin{equation}\label{eq:beta}
X+(w-1)\,Y=\frac{w^{n}}{\binom{N}{m}(w-1)^{k}}.
\end{equation}
\end{theorem}

\begin{proof}
Substituting $v=t\lambda$ gives $A=\int_0^1f(t\lambda)/f(\lambda)\,dt$, and $(1-t\lambda)/(1-\lambda)=t+(1-t)w'$. Substituting $v=1-s(1-\lambda)$ gives the formula for $B$. Expanding the binomials and using $\int_0^1t^{N-j}(1-t)^jdt=j!(N-j)!/n!$ gives \eqref{eq:XY}. Since $\lambda f(\lambda)A=\int_0^\lambda f$ and $(1-\lambda)f(\lambda)B=\int_\lambda^1f$, their sum is \eqref{eq:beta0}. Multiplying by $n/(\lambda f(\lambda))=nw^n/(w-1)^k$ gives \eqref{eq:beta}.
\end{proof}

The quotient at the critical point of multiplicity $k$ is $Y$, the polynomial indexed by the other multiplicity. Three coordinates for the base point are useful, each adapted to one regime.

\emph{(i) The coalescence coordinate $w=1/\lambda$.} As $w\to0$, $X,Y\to1$. This limit is the extremal case of the dual problem: after the normalization $z\mapsto(z-\lambda)/\lambda$, which sends the base point to $0$, the critical points move to $-1$ and $1/\lambda-1$, and the critical points coalesce as $\lambda\to\infty$.

\emph{(ii) The scaled coordinate $\eta=N(\lambda-1)$.} This coordinate measures the base point from the critical point $1$ in units of $1/N$. With $\xi=u-1=\eta/N$, where $u=1/w=\lambda$, the formula for $B$ becomes
\begin{equation}\label{eq:Yint}
Y=n\int_0^1s^k\rho_N(s)\,ds,\qquad \rho_N(s)=\Big(\frac{1+s\eta/N}{1+\eta/N}\Big)^{m},
\end{equation}
because $s+(1-s)w=(1+s\xi)/u$. As $N\to\infty$ with $k$ fixed, $(\operatorname{Re}Y-1)/N\to\operatorname{Re}\Phi_k(\eta)$, where
\[
\Phi_k(\eta)=\int_0^1(1-s)^ke^{-s\eta}\,ds .
\]
The function $\Phi_k$ is a finite Laplace transform. The same limit, of rescaled repeated or fractional integrals converging to a Laplace transform, governs the motion of zeros of entire functions under fractional integration \cite{Lawless02}.

\emph{(iii) The segment coordinate $q=\lambda/(1-\lambda)\in(0,\infty)$ for $\lambda\in(0,1)$.} Here $w'=1+q$ and $w=1+1/q$, so that $A=p_k(1+q)/n$ and $B=p_m(1+1/q)/n$. Expanding about $q=0$ and $q=\infty$ instead gives
\begin{equation}\label{eq:segment}
A(q)=\sum_{j=0}^k\binom kj\omega_{m,j}\,q^j,\qquad B(q)=\sum_{j=0}^m\binom mj\omega_{k,j}\,q^{-j},\qquad \omega_{a,j}=\frac{a!\,j!}{(a+j+1)!}.
\end{equation}
All coefficients are positive ratios of factorials. For fixed $m$, $k\to\infty$, and $q=c/k$, we have $A(q)\to\int_0^1t^me^{c(1-t)}dt=\Phi_m(-c)$.

The correspondence between the two problems is summarized in Table~\ref{tab:dict}.

\begin{table}[ht]
\centering\small
\begin{tabular}{@{}p{0.27\textwidth}p{0.33\textwidth}p{0.33\textwidth}@{}}
\toprule
& Dual problem (Part I) & Smale's problem (Part II)\\
\midrule
Statement & $\max(|X|,|Y|)\ge1$ & $\min(|A|,|B|)\le K$\\
Hard regime & base point far away ($w\to0$) & base point between the critical points\\
Main tool & Abel summation and a boundary estimate & triangle inequality on the lens\\
Beta identity & $X=(1-w)Y+O(w^n)$ near coalescence \eqref{eq:beta} & $K(m,k)=\beta_0/f(\lambda_c)$ from \eqref{eq:beta0}\\
Positivity of coefficients & $p_k(1)>1$; $\operatorname{Re}Y$ on lines & collapse onto the segment\\
Large degree, fixed $k$ or $m$ & $\operatorname{Re}\Phi_k>0$ on the lines of Proposition~\ref{prop:polya} (P\'olya) & $\Phi_m(-c)\to\frac1{m+1}$ as $c\downarrow0$\\
Extremal configuration & coalescence ($w\to0$) & crossing point $\lambda_c$ on the segment\\
\bottomrule
\end{tabular}
\caption{The two mean value problems for two critical points, in the shared framework.}
\label{tab:dict}
\end{table}

\bigskip
\begin{center}\textsc{Part I. The dual mean value conjecture}\end{center}

\section{Local rigidity}\label{sec:local}

\begin{theorem}[Sharp effective local rigidity]\label{thm:local}
For all integers $m,k\ge1$ and all $w$ with $0<|w|\le\frac1{100}$,
\[
\log\max(|X|,|Y|)\ \ge\ \kappa_0|w|^2(1-50|w|)\ \ge\ \tfrac12\kappa_0|w|^2,\qquad \kappa_0=\frac{mk}{N^2}\Big(\frac12+\frac1{N-1}\Big).
\]
Moreover $\lim_{r\to0^+}r^{-2}\min_{|w|=r}\log\max(|X|,|Y|)=\kappa_0$.
\end{theorem}

\begin{proof}
Put $a_1=m/N$, $a_2=m(m-1)/(N(N-1))$, $b_1=k/N$, $b_2=k(k-1)/(N(N-1))$, $\alpha=a_2-\frac12a_1^2$, $\beta=b_2-b_1-\frac12b_1^2$, and $r=|w|\le\frac1{100}$. Since $(m-i)/(N-i)\le m/N$, we have $0\le\binom mj/\binom Nj\le a_1^j$, and similarly $0\le\binom kj/\binom Nj\le b_1^j$.

\emph{Step 1.} Write $Y=1+u_Y$ with $u_Y=a_1w+a_2w^2+R_Y$. Geometric bounds give $|R_Y|\le\frac43a_1^3r^3$, $|u_Y|\le\frac43a_1r\le\frac13$, $|u_Y-a_1w|\le\frac43a_1^2r^2$, and $|u_Y+a_1w|\le\frac73a_1r$, so $\frac12|u_Y^2-a_1^2w^2|\le\frac{14}9a_1^3r^3$. Also $|\log(1+u_Y)-u_Y+\frac12u_Y^2|\le|u_Y|^3/(3(1-|u_Y|))\le\frac{32}{27}a_1^3r^3$. Summing,
\[
\big|\log|Y|-\operatorname{Re}(a_1w+\alpha w^2)\big|\le\tfrac{110}{27}a_1^3r^3\le\tfrac{110}{27}a_1r^3 .
\]
\emph{Step 2.} With $w'=-w-w^2-w^3/(1-w)$, $|w'|\le\frac43r$ and $b_1|w'|\le\frac13$. Writing $X=1+u_X$, $u_X=b_1w'+b_2w'^2+R_X$, the same estimates give $|R_X|\le\frac{32}9b_1^3r^3$, $|u_X|\le2b_1r$, $|b_1(w'+w+w^2)|\le\frac43b_1r^3$, $|b_2(w'^2-w^2)|\le4b_1^2r^3$, $|u_X+b_1w|\le4b_1r^2$ (so that, with $|u_X-b_1w|\le3b_1r$, $\frac12|u_X^2-b_1^2w^2|\le6b_1^2r^3$), and a logarithmic remainder at most $\frac{16}3b_1^3r^3$. Hence
\[
\big|\log|X|-\operatorname{Re}(-b_1w+\beta w^2)\big|\le\tfrac{182}9b_1r^3 .
\]
\emph{Step 3.} We have $|\alpha|\le\frac12a_1$, $|\beta|\le\frac32b_1$, $a_1+b_1=1$, $a_1b_1\le2\kappa_0$, and $\kappa_0<\min(a_1,b_1)$. A direct computation (checked in exact arithmetic) gives $b_1\alpha+a_1\beta=-\kappa_0$. Write $w=re^{i\theta}$. If $\cos\theta>3r$, then $\log|Y|\ge a_1r(3r-\frac12r-\frac{110}{27}r^2)>a_1r^2>\kappa_0r^2$. If $\cos\theta<-3r$, then $\log|X|\ge b_1r(3r-\frac32r-\frac{182}9r^2)>b_1r^2>\kappa_0r^2$. If $|\cos\theta|\le3r$, then $\cos2\theta\le18r^2-1$, and the convex combination $b_1\log|Y|+a_1\log|X|$, which has no linear term and is at most the maximum, satisfies
\[
\max(\log|X|,\log|Y|)\ge\kappa_0r^2(1-18r^2)-\big(\tfrac{110}{27}+\tfrac{182}9\big)a_1b_1r^3\ge\kappa_0r^2(1-48.6r-18r^2)\ge\kappa_0r^2(1-50r).
\]
For the limit, the bounds above give $\log|Y|>0>\log|X|$ at $\cos\theta=3r$ and $\log|X|>0>\log|Y|$ at $\cos\theta=-3r$. By the intermediate value theorem there is an angle $\theta^*(r)$ with $|\cos\theta^*|<3r$ and $\log|X|=\log|Y|$. There the maximum equals the convex combination, which is $-\kappa_0r^2\cos2\theta^*+O(r^3)=\kappa_0r^2(1+O(r))$.
\end{proof}

For fixed $n$, minimizing $\kappa_0$ over the split gives $(N+1)/(2N^2)\approx1/(2n)$, attained at $m=1$ or $k=1$; this value is the order of the margin seen globally (Problem~\ref{prob:margin}).

\subsection*{Arbitrary critical configurations near coalescence}
The same computation works for any configuration with at least two distinct critical points, and the computation shows that two critical points are the hardest case near coalescence. Let $P'=\prod_{i=1}^r(z-c_i)^{m_i}$ with $N=\sum m_i=n-1$, let $\bar c=\frac1N\sum m_ic_i$ be the weighted centroid, and let $a\ne\bar c$ be the base point. Logarithms are taken on the branch with $\log1=0$. Put
\[
Q_j=\frac{n\,(P(c_j)-P(a))}{(c_j-a)P'(a)},\qquad u_j=\frac{c_j-\bar c}{a-\bar c},\qquad v=\frac1N\sum_im_i\Big(\frac{c_i-\bar c}{a-\bar c}\Big)^2 .
\]
Conjecture~\ref{conj:dual} at $a$ says $\max_j|Q_j|\ge1$.

\begin{theorem}[Second-order expansion]\label{thm:general}
As $\delta=\max_i|c_i-\bar c|/|a-\bar c|\to0$ with $n$ and the shape of the configuration fixed,
\[
\log Q_j=u_j+\tfrac12u_j^2-\tfrac N{N-1}\,v+O(\delta^3).
\]
Consequently:
\begin{enumerate}
\item[(a)] If the critical points are not collinear, then $\max_j\log|Q_j|\ge h\,\delta+O(\delta^2)$, where $h>0$ is the minimum over directions of the support function of $\{(c_j-\bar c)/\max_i|c_i-\bar c|\}$. The dual conjecture then holds near coalescence with a margin linear in $\delta$.
\item[(b)] If the critical points lie on a line, rotate the line to the real axis and write $c_j-\bar c=\delta\,\zeta_j\,|a-\bar c|$ with real $\zeta_j$, $\max_j|\zeta_j|=1$, and $\mathrm{Var}=\frac1N\sum m_j\zeta_j^2$. Then
\[
\min_{|a-\bar c|=\text{const}}\ \max_j\log|Q_j|=\kappa\,\delta^2+O(\delta^3),\qquad\kappa=\frac N{N-1}\mathrm{Var}-\frac12\min\{\zeta_+|\zeta_-|\},
\]
the minimum running over pairs $\zeta_-\le0\le\zeta_+$ of the $\zeta_j$. In particular $\kappa\ge(\frac12+\frac1{N-1})\mathrm{Var}>0$, with equality for two critical points and strict inequality for three or more. For two critical points $\delta=\frac{\max(m,k)}N|w|(1+O(|w|))$, and $\kappa\delta^2=\kappa_0|w|^2(1+O(|w|))$ recovers the constant $\kappa_0$ of Theorem~\ref{thm:local}.
\end{enumerate}
\end{theorem}

\begin{proof}
Put $\bar c=0$, and parametrize the segment from $a$ to $c_j$ by $z=sa+tc_j$, $s=1-t$. Then $(z-c_i)/(a-c_i)=s+t\delta_{ij}$ with $\delta_{ij}=(c_j-c_i)/(a-c_i)$, so $Q_j=n\int_0^1s^N\prod_i(1+\frac ts\delta_{ij})^{m_i}\,ds$. Expanding the product (a polynomial in the $\delta_{ij}$) uses the exact moments $n\int_0^1s^{N-p}t^p\,ds=p!\,(N-p)!\,n/(N+1)!$, which are $\frac1N$ for $p=1$ and $\frac2{N(N-1)}$ for $p=2$. With $e_1=\sum m_i\delta_{ij}=Nu_j-Nv+O(\delta^3)$ and $\sum m_i\delta_{ij}^2=N(u_j^2+v)+O(\delta^3)$,
\[
Q_j=1+\tfrac1Ne_1+\tfrac1{N(N-1)}\big(e_1^2-\textstyle\sum m_i\delta_{ij}^2\big)+O(\delta^3)=1+u_j+u_j^2-\tfrac N{N-1}v+O(\delta^3),
\]
and taking logarithms gives the expansion. For (a), $\sum m_ju_j=0$ with positive weights, so $\max_j\operatorname{Re}u_j\ge0$, with equality only if every $u_j$ is purely imaginary, that is, only if the critical points lie on a line perpendicular to $a-\bar c$. For (b), write $a-\bar c=|a-\bar c|e^{i(\pi/2+\varphi)}$. Then $u_j=-\delta\zeta_je^{-i\varphi}\cdot i$, so $\operatorname{Re}u_j=-\delta\zeta_j\sin\varphi$, and $\operatorname{Re}(\frac12u_j^2-\frac N{N-1}v)=\delta^2\cos2\varphi\,(\frac N{N-1}\mathrm{Var}-\frac12\zeta_j^2)=\delta^2(\frac N{N-1}\mathrm{Var}-\frac12\zeta_j^2)+O(\delta^2\varphi^2)$. The perpendicular direction gives an upper bound of order $\delta^2$. Since the extreme coordinates have opposite signs, the linear term bounds the maximum below by $c\delta|\sin\varphi|-O(\delta^2)$ for some shape-dependent $c>0$. Thus, up to reflection, any minimizing direction has $\varphi=O(\delta)$. With $\varphi=-\delta\phi$ and $\phi$ bounded, the minimum over $\phi$ of $\max_j(\zeta_j\phi+q_j)$ (where $q_j=\frac N{N-1}\mathrm{Var}-\frac12\zeta_j^2$) equals, by linear-programming duality, the maximum of $\sum p_jq_j$ over probability vectors with $\sum p_j\zeta_j=0$. That maximum is attained on at most two points (a mass at zero is allowed), denoted by $\zeta_-\le0\le\zeta_+$, where $\sum p_j\zeta_j^2=\zeta_+|\zeta_-|$, which gives $\kappa$. The weights $p_j=m_j/N$ give the lower bound. For three or more distinct sites these positive weights cannot minimize the second moment. Indeed, on any three sites one can perturb the weights in either direction while preserving mass and mean. The second moment changes because the three Vandermonde columns are independent.
\end{proof}

Thus noncollinear configurations are rigid to first order, and among collinear ones two critical points minimize $\kappa/\mathrm{Var}$. For example, with equal multiplicities, the equilateral triangle gives $h=\frac12$, the square gives $h=\frac1{\sqrt2}$, and the collinear configuration $-1,0,1$ with multiplicities $1,2,1$ gives $\kappa=\frac23$ (against the bound $\frac5{12}$). The remainder is in fact bounded uniformly in $n$.

\begin{theorem}[Effective rigidity for arbitrary configurations]\label{thm:effective}
In the notation above, with $n\ge3$ and $0<\delta\le\frac1{10}$,
\[
\Big|\log Q_j-\big(u_j+\tfrac12u_j^2-\tfrac N{N-1}v\big)\Big|\le54.8\,\delta^3\qquad(1\le j\le r).
\]
Consequently, for every configuration of critical points and every base point:
\begin{enumerate}
\item[(a)] if the configuration is not collinear and $\delta\le\min(\frac1{10},\frac h8)$, then $\max_j\log|Q_j|\ge h\delta-\frac52\delta^2-54.8\delta^3>0$;
\item[(b)] if the configuration is collinear and $\delta<\mathrm{Var}/220$, then $\max_j\log|Q_j|>0$.
\end{enumerate}
In particular the dual conjecture holds, with explicit constants, for every configuration close enough to coalescence.
\end{theorem}

\begin{proof}
Put $\bar c=0$ and $a=1$, so $u_i=c_i$, $|u_i|\le\delta$, $\sum m_iu_i=0$, and $|v|\le\delta^2$. Let $x$ be the multiset of the $\delta_{ij}=(u_j-u_i)/(1-u_i)$, each repeated $m_i$ times. Expanding the product in the proof of Theorem~\ref{thm:general} gives the exact identity $Q_j=\sum_{p=0}^N\binom Np^{-1}e_p(x)$, with $e_p$ the elementary symmetric polynomials. Each $|\delta_{ij}|\le M:=2\delta/(1-\delta)\le\frac{20}9\delta$, and $e_p$ has $\binom Np$ terms, so $|\binom Np^{-1}e_p|\le M^p$, uniformly in $N$. Hence the tail $\sum_{p\ge3}$ is at most $M^3/(1-M)\le14.11\,\delta^3$. Next, $\frac1{1-u_i}=1+u_i+\frac{u_i^2}{1-u_i}$ and $\sum m_iu_i=0$ give $e_1/N=u_j-v+r_1$ with $|r_1|\le2.23\,\delta^3$. For $p=2$, $e_2/\binom N2=\frac N{N-1}(e_1/N)^2-\frac1{N(N-1)}\sum m_i\delta_{ij}^2$. Here $(e_1/N)^2=u_j^2+E_a$ with $|E_a|\le|e_1/N-u_j|\,|e_1/N+u_j|\le1.223\delta^2\cdot2.123\delta\le2.60\,\delta^3$, and $\frac1N\sum m_i\delta_{ij}^2=u_j^2+v+E_b$ with $|E_b|\le4\delta^2\cdot\frac{2\delta+\delta^2}{0.81}\le10.38\,\delta^3$. Since $N/(N-1)\le2$, these estimates give $Q_j=1+W$ with $W=u_j+u_j^2-\frac N{N-1}v+\Delta$ and $|\Delta|\le(14.11+2.23+5.20+10.38)\delta^3=31.92\,\delta^3$. Finally $|W|\le M/(1-M)\le\frac{20}7\delta\le2/7$, so $|\log(1+W)-W+\frac12W^2|\le|W|^3/(3(1-|W|))\le10.89\,\delta^3$, and $\frac12W^2=\frac12u_j^2+\frac12(W-u_j)(W+u_j)$ with $|W-u_j|\le6.20\,\delta^2$ and $|W+u_j|\le3.86\,\delta$, which contributes at most $11.97\,\delta^3$. The total is $31.92+10.89+11.97=54.78<54.8$ (times $\delta^3$).

(a) $\max_j\operatorname{Re}u_j\ge h\delta$ by the definition of $h$, and $|\frac12u_j^2-\frac N{N-1}v|\le\frac52\delta^2$. For $\delta\le\frac1{10}$, $\frac52\delta+54.8\delta^2\le7.98\delta<8\delta\le h$.

(b) Rotate the line to $\mathbb R$, take $\max|\zeta_j|=1$, and write $a-\bar c=|a-\bar c|e^{i(\pi/2+\varphi)}$ with $|\varphi|\le\frac\pi2$ (replacing $\zeta$ by $-\zeta$ if needed). If $|\sin\varphi|\le\frac12$, then $\cos2\varphi\ge\frac12$, and averaging with the optimal two-point weights of Theorem~\ref{thm:general}(b), which cancel the linear terms exactly, gives $\max_j\log|Q_j|\ge\frac12\kappa\delta^2-54.8\delta^3>0$, since $\kappa>\frac12\mathrm{Var}$ and $\delta<\mathrm{Var}/220$. If $|\sin\varphi|>\frac12$, let $M_\pm=\max_j(\pm\zeta_j)$; then $\mathrm{Var}\le M_+M_-\le\min(M_+,M_-)$, because $(M_+-\zeta_j)(\zeta_j+M_-)\ge0$ and $\sum m_j\zeta_j=0$. So some $j$ has $\operatorname{Re}u_j=-\delta\zeta_j\sin\varphi\ge\frac12\delta\mathrm{Var}$, and $\log|Q_j|\ge\frac12\delta\mathrm{Var}-\frac52\delta^2-54.8\delta^3>0$.
\end{proof}

In $4{,}000$ random trials the ratio of the remainder to $\delta^3$ stayed below $2.5$ (\texttt{effective\_check.py}). Theorem~\ref{thm:effective} makes the coalescence regime explicit, the regime in which the high-degree argument of \cite{Goel} is not effective.

\section{A reduction to one curve}\label{sec:reduction}

Let $\Omega=\{w\in\mathbb C\setminus\{1\}:|X(w)|<1\}$ and $\Gamma=\{w\ne1:|X(w)|=1\}$. Note that $0\in\Gamma$.

\begin{theorem}[Reduction]\label{thm:reduction}
Fix $m,k\ge1$. If $\operatorname{Re}Y>1$ on $\Gamma\setminus\{0\}$, then $\max(|X|,|Y|)>1$ for every $w\in\mathbb C\setminus\{0,1\}$. That is, Conjecture~\ref{conj:dual} holds, strictly for all polynomials with critical multiplicities $(m,k)$. Moreover $\operatorname{Re}Y>1$ on $\Omega$, so the critical point of multiplicity $k$ serves wherever the other one fails.
\end{theorem}

\begin{proof}
As $w\to1$, $|w'|\to\infty$ and $|X|\to\infty$. As $w\to\infty$, $w'\to1$ and $X\to p_k(1)=\sum_j\binom kj\binom Nj^{-1}>1$. Hence $\Omega$ is a bounded open set whose closure avoids $1$. Moreover $\partial\Omega=\Gamma$: by the minimum modulus principle the nonconstant function $X$ has no point with $|X|=1$ that is a local minimum of $|X|$, so every point of $\Gamma$ is a limit of points of $\Omega$. Thus $\mathbb C\setminus\{0,1\}$ is the disjoint union of $\Omega$, $\Gamma\setminus\{0\}$, and $\{|X|>1\}$. The function $\operatorname{Re}Y$ is harmonic and nonconstant, since $Y$ is a polynomial of degree $m\ge1$. On each component of $\Omega$, $\operatorname{Re}Y$ is therefore bounded below by its boundary values, which are at least $1$ (with $\operatorname{Re}Y=1$ only at $w=0$). By the strong minimum principle, $\operatorname{Re}Y>1$ in $\Omega$. Thus $|Y|>1$ on $\Omega\cup(\Gamma\setminus\{0\})$, while $|X|>1$ on the third set.
\end{proof}

\begin{conjecture}\label{conj:two}
For all $m,k\ge1$, $\operatorname{Re}Y>1$ on $\Gamma\setminus\{0\}$.
\end{conjecture}

\begin{figure}[t]
\centering
\includegraphics[width=\textwidth]{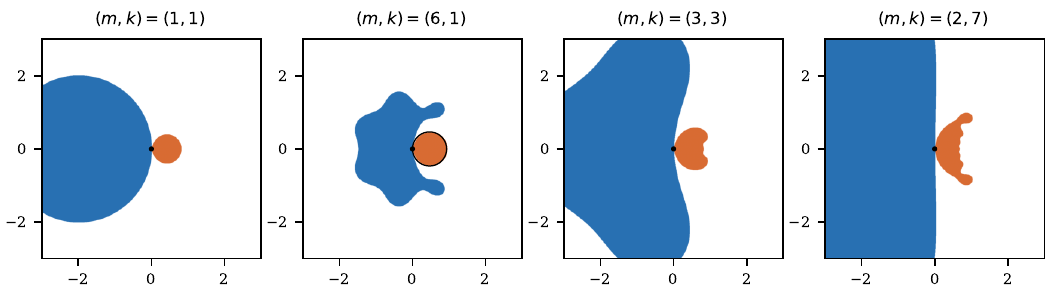}
\caption{The regions $\{|Y|<1\}$ (blue) and $\{|X|<1\}$ (orange) in the $w$-plane (horizontal axis $\operatorname{Re}w$, vertical axis $\operatorname{Im}w$) for four pairs $(m,k)$. The open regions are disjoint, as the conjecture requires; their closures meet only at $w=0$, the extremal limit, which both open regions exclude. The black dot marks $w=0$. For $(6,1)$ the orange region is the disk of Lemma~\ref{lem:disk}, outlined in black.}
\label{fig:regions}
\end{figure}

By Theorem~\ref{thm:reduction} this would give another proof of the strict dual inequality, with a real-part rule. Figure~\ref{fig:regions} shows the regions for four pairs. Conjecture~\ref{conj:two} holds for $k\le39$ and all $m$, by Theorems~\ref{thm:kall} and \ref{thm:fpolya}, since $\Gamma\setminus\{0\}\subset\{|X|\le1\}$. In the next three sections, we prove the conjecture for $k=1,2,3$ in a stronger form: $\Gamma\setminus\{0\}$ lies in an explicit closed half-plane $\{\operatorname{Re}\eta\ge\sigma\}$ on which $\operatorname{Re}Y>1$ by Theorem~\ref{thm:fpolya}, which is proved independently in Section~\ref{sec:fpolya}.

\section{The family with a simple critical point}\label{sec:k1}

Take $k=1$ and $m=N-1$. Since $\binom{N-1}{i}/\binom Ni=1-i/N$, Theorem~\ref{thm:reform} gives
\begin{equation}\label{eq:family}
X=1+\frac{w}{N(w-1)}=\frac{(N+1)w-N}{N(w-1)},\qquad Y=\sum_{i=0}^{N-1}\Big(1-\frac iN\Big)w^i .
\end{equation}

\begin{lemma}\label{lem:disk}
$|X|<1$ if and only if $\operatorname{Re}\eta>\frac12$. In the $w$-plane, this region is the disk $\{|w-\rho_0|<\rho_0\}$, $\rho_0=N/(2N+1)$.
\end{lemma}

\begin{proof}
The condition $|(N+1)w-N|<N|w-1|$ defines the Apollonius disk of the points $N/(N+1)$ and $1$ with ratio $N/(N+1)$. The disk has center $\rho_0$ and radius $\rho_0$. The map $w\mapsto u=1/w$ sends the boundary circle to the line $\operatorname{Re}u=1+1/(2N)$, that is, $\operatorname{Re}\eta=\frac12$.
\end{proof}

\begin{theorem}\label{thm:k1}
Let $P$ be a complex polynomial of degree $n\ge3$, with one simple critical point and one critical point of multiplicity $n-2$. Then for every noncritical $a$, some critical point $c$ satisfies \eqref{eq:dual} with strict inequality. In the normalized coordinates, the point at $0$ satisfies the strict inequality for $\operatorname{Re}a<1+1/(2N)$. The point at $1$ satisfies the strict inequality for $\operatorname{Re}a\ge1+1/(2N)$. On the dividing line $|X|=1$.
\end{theorem}

\begin{proof}
By Lemma~\ref{lem:disk}, $\Gamma\setminus\{0\}$ is the line $\operatorname{Re}\eta=\frac12$, that is, $\operatorname{Re}\lambda=1+\frac1{2N}$. Here $c^*=1$ in Theorem~\ref{thm:fpolya} ($c^*=0$ if $N=2$), so $\operatorname{Re}Y>1$ on this line. Apply Theorem~\ref{thm:reduction}. On the line itself $|Y|>1$, which gives strictness at $1$.
\end{proof}

\section{The family with a double critical point}\label{sec:k2}

Take $k=2$, $m=N-2$, and $N\ge3$. Put $c=N/(N-1)$ and $t=1/\eta$. Since $w'=-N/\eta$,
\begin{equation}\label{eq:X2}
X=1+\frac2Nw'+\frac2{N(N-1)}w'^2=1-2t+2ct^2 .
\end{equation}

\begin{lemma}[Containment]\label{lem:contain2}
If $|X|\le1$, then $\operatorname{Re}\eta>\sigma_N:=1-c=-\frac1{N-1}$. In the $w$-plane, $\Gamma\cup\Omega$ lies in the disk $\{\operatorname{Re}(1/w)>1-\frac1{N(N-1)}\}$, except for the point $w=0$.
\end{lemma}

\begin{proof}
We have $|X|=|\eta^2-2\eta+2c|/|\eta|^2$. With $\eta=x+iy$, a direct expansion gives
\[
|\eta^2-2\eta+2c|^2-|\eta|^4=4(c-x)(x^2-x+c)+4y^2(1-c-x).
\]
If $x\le1-c$, then $c-x\ge2c-1>0$, $x^2-x+c>0$ (since $4c>1$), and $1-c-x\ge0$. So the right side is positive and $|X|>1$.
\end{proof}

\begin{theorem}\label{thm:k2}
Let $P$ be a complex polynomial of degree $n\ge4$, with one double critical point and one critical point of multiplicity $n-3$. Then for every noncritical $a$, some critical point $c$ satisfies \eqref{eq:dual} with strict inequality. With the $(n-3)$-fold critical point at $0$ and the double one at $1$, the $(n-3)$-fold point serves when $\operatorname{Re}a\le1-\frac1{(n-1)(n-2)}$, and the double point serves otherwise.
\end{theorem}

\begin{proof}
By Lemma~\ref{lem:contain2}, $\Gamma\setminus\{0\}$ lies in $\{\operatorname{Re}\lambda>1-\frac1{N(N-1)}\}$. This half-plane lies in that of Theorem~\ref{thm:fpolya}: for $m=1$, $c^*=0$, and for $m\ge2$, $2-\frac1N>\sqrt2>\sqrt{2(N-3)/(N-2)}$ (see the remark after that theorem). So $\operatorname{Re}Y>1$ on $\Gamma\setminus\{0\}$. Apply Theorem~\ref{thm:reduction}. The rule follows because $\eta=N(a-1)$ and $|X|>1$ when $\operatorname{Re}\eta\le\sigma_N$.
\end{proof}

\section{The family with a triple critical point}\label{sec:k3}

Take $k=3$, $m=N-3$, and $N\ge4$. Put $c_2=N/(N-1)$, $c_3=N^2/((N-1)(N-2))$, and $t=1/\eta$, so that
\[
X=1-3t+6c_2t^2-6c_3t^3,\qquad \eta^3X=Q(\eta):=\eta^3-3\eta^2+6c_2\eta-6c_3 .
\]
As $\eta\to\infty$ along $\Gamma$, $\operatorname{Re}\eta\to((2-k)N-k)/(2(N-1))$. Indeed, with $t=1/\eta$, $X=1-kt+\frac{k(k-1)N}{N-1}t^2+O(t^3)$, and $|X|^2=1$ with $\eta=x+iy$, $y\to\infty$, gives $-2kx+k^2-\frac{2k(k-1)N}{N-1}+o(1)=0$ after multiplication by $|\eta|^2$. So $x=O(1)$, and then $x$ tends to the stated limit. This limit formula holds for every $k$. In particular, the formula gives $\frac12$, $-\frac1{N-1}$, and $-\frac12-\frac2{N-1}$ for $k=1,2,3$. We use the line
\[
\operatorname{Re}\eta=\sigma_3(N):=-\frac12-\frac3{N-1}=-\frac{N+5}{2(N-1)} .
\]

\begin{lemma}[Containment]\label{lem:contain3}
If $|X|\le1$, then $\operatorname{Re}\eta>\sigma_3(N)$.
\end{lemma}

\begin{proof}
Write $N=4+M$, $2(N-1)\operatorname{Re}\eta=-(N+5)-S$, and $V=(\operatorname{Im}\eta)^2$. Then $D=(2(N-1))^6(N-1)^2(N-2)^2\,(|Q(\eta)|^2-|\eta|^6)$ is a polynomial in $(M,S,V)$ with integer coefficients and $109$ monomials, computed in exact arithmetic. Every coefficient is nonnegative except four, and all four lie in the coefficient $d_1(M)$ of $S^0V^1$. That polynomial has one sign change, so the polynomial is negative only for $M\in\{0,1\}$. For those two values, $d_1^2<4d_0d_2$, where $d_0(M)>0$ and $d_2(M)\ge0$ are the coefficients of $S^0V^0$ and $S^0V^2$. Hence $D>0$ whenever $S\ge0$, as required.
\end{proof}

\begin{theorem}\label{thm:k3}
Let $P$ be a complex polynomial of degree $n\ge5$, with one triple critical point and one critical point of multiplicity $n-4$. Then for every noncritical $a$, some critical point $c$ satisfies \eqref{eq:dual} with strict inequality. With the $(n-4)$-fold critical point at $0$ and the triple one at $1$, the $(n-4)$-fold point serves when $\operatorname{Re}a\le1-\frac{n+4}{2(n-1)(n-2)}$, and the triple point serves otherwise.
\end{theorem}

\begin{proof}
For $n=5$ ($N=4$, $m=1$) we have $Y=1+w/4$, and Lemma~\ref{lem:contain3} gives $\operatorname{Re}\lambda>1-\frac{3}{8}>0$ on the half-plane, hence $\operatorname{Re}w>0$ and $\operatorname{Re}Y>1$. For $n\ge6$, Lemma~\ref{lem:contain3} puts $\Gamma\setminus\{0\}$ in $\{\operatorname{Re}\eta>\sigma_3(N)\}$. This half-plane lies in the half-plane of Theorem~\ref{thm:fpolya}, because $3+(N-1)\sigma_3(N)/N=5(N-1)/(2N)\ge2>\sqrt3$ (see the remark after that theorem). Apply Theorem~\ref{thm:reduction}. The threshold is $1+\sigma_3(N)/N$ with $N=n-1$.
\end{proof}

\section{Fixed \texorpdfstring{$k$}{k} in the large-degree limit}\label{sec:limit}

For fixed $k$ and $N\to\infty$, with $\eta$ fixed, \eqref{eq:XY} and \eqref{eq:Yint} give
\[
X\to X_\infty(\eta)=\sum_{j=0}^kk^{\underline j}(-1/\eta)^j=\int_0^\infty e^{-x}\Big(1-\frac x\eta\Big)^kdx,\qquad \frac{\operatorname{Re}Y-1}N\to\operatorname{Re}\Phi_k(\eta),
\]
where
\[
\Phi_k(\eta)=\int_0^1(1-s)^ke^{-s\eta}\,ds .
\]
Note that $\eta^kX_\infty(\eta)=(-1)^kk!\,T_k(-\eta)$, where $T_k(z)=\sum_{i\le k}z^i/i!$ is the Taylor section of $e^z$. So $|X_\infty|<1$ says that the last term $z^k/k!$ of the section dominates the whole section at $z=-\eta$. This dominance of the last term is the factorial-fraction structure of \cite{ARD}, and the setting of Szeg\H{o}'s theorem on the zeros of $T_k(kz)$ \cite{Szego}, which is also recovered by the fractional-integration approach of \cite{Lawless02}, and of the zero-free regions of Saff and Varga \cite{SaffVarga}.

\begin{proposition}[Limit mechanism]\label{prop:polya}
Let $k\ge2$ and $\operatorname{Re}\eta\ge-(k-\sqrt k)$, or $k=1$ and $\operatorname{Re}\eta>0$. Then $\operatorname{Re}\Phi_k(\eta)>0$. (For $k=1$ and $\operatorname{Re}\eta=0$, $\operatorname{Re}\Phi_1$ vanishes at $\eta=2\pi ij$, $j\ne0$, where $\Phi_1(2\pi ij)=-i/(2\pi j)$.)
\end{proposition}

\begin{proof}
Write $\eta=\sigma+iy$ and $f(s)=(1-s)^ke^{-\sigma s}$, so that $\operatorname{Re}\Phi_k=\int_0^1f(s)\cos(sy)\,ds$. For $y=0$, this integral is positive. We claim that $f$ is decreasing and convex on $[0,1]$ with $f(1)=0$. Indeed, $f'=e^{-\sigma s}(1-s)^{k-1}[-\sigma(1-s)-k]\le0$, because $|\sigma|<k$ when $\sigma<0$. Also $f''=e^{-\sigma s}(1-s)^{k-2}h(1-s)$ with $h(x)=\sigma^2x^2+2\sigma kx+k(k-1)$. If $\sigma\ge0$, then $h\ge0$. If $\sigma<0$, then $h$ decreases on $[0,1]$ (its vertex is at $k/|\sigma|>1$), and $h(1)=(\sigma+k)^2-k\ge0$, because $\sigma+k\ge\sqrt k$. (For $k=1$, $f''=e^{-\sigma s}(\sigma^2(1-s)+2\sigma)>0$ for $\sigma>0$.) Integrating by parts twice, for $y\ne0$,
\[
\int_0^1f(s)\cos(sy)\,ds=\frac{f'(1)\cos y-f'(0)}{y^2}-\frac1{y^2}\int_0^1f''(s)\cos(sy)\,ds\ \ge\ \frac{f'(1)(\cos y-1)}{y^2}\ \ge0.
\]
Here $f'(1)=0$ for $k\ge2$ and $f'(1)=-e^{-\sigma}<0$ for $k=1$, so $f'(1)(\cos y-1)\ge0$. Since $\int_0^1f''=f'(1)-f'(0)$, the two sides of the first inequality differ by $y^{-2}\int_0^1f''(s)(1-\cos sy)\,ds\ge0$, and this difference is positive because $f''>0$ on a set of positive measure. This argument is the classical one behind P\'olya's criterion \cite{Polya}.
\end{proof}

\begin{theorem}[Limit containment]\label{thm:limcontain}
For every $k\ge1$, $|X_\infty(\eta)|\le1$ and $0<|\eta|<\infty$ imply $\operatorname{Re}\eta>-(k-\sqrt k)$. Equivalently, $|k!\,T_k(z)|>|z|^k$ whenever $\operatorname{Re}z\ge k-\sqrt k$.
\end{theorem}

So in the limit the mechanism of Theorems~\ref{thm:k1} and \ref{thm:k2} works for every $k$: by Proposition~\ref{prop:polya}, $\operatorname{Re}\Phi_k>0$ on the whole limiting region $\{|X_\infty|\le1\}$. The proof has a finite part and an analytic part. For small $k$ the following sharper lines also hold.

\begin{theorem}\label{thm:contain}
For $k=1$ and $\eta\ne0$, $|X_\infty(\eta)|\le1$ if and only if $\operatorname{Re}\eta\ge\frac12$. For $2\le k\le14$, $|X_\infty|\le1$ implies $\operatorname{Re}\eta>\sigma$ with $\sigma=1-\frac k2$ for $2\le k\le4$ (sharp), with $\sigma=-k/2$ for $4\le k\le9$, and with $\sigma=-3k/5$ for $7\le k\le14$. Each of these lines lies in the half-plane of Proposition~\ref{prop:polya}.
\end{theorem}

\begin{proof}
For $k=1$, $X_\infty=1-\eta^{-1}$ and $|X_\infty|^2-1=(1-2\operatorname{Re}\eta)/|\eta|^2$. For $k=2$ use Lemma~\ref{lem:contain2} with $c=1$. For $k=3,4$, with $z=-\eta=x+iy$ and $S=y^2$, there are the exact identities
\[
|z^3+3z^2+6z+6|^2-|z|^6=3(2x-1)S^2+6x^2(2x+3)S+(3x^2+6x+6)(2x^3+3x^2+6x+6),
\]
\begin{multline*}
|z^4+4z^3+12z^2+24z+24|^2-|z|^8=8(x-1)S^3+24x(x-1)(x+2)S^2\\
+24x^3(x^2+3x+4)S+\big[(x^4+4x^3+12x^2+24x+24)^2-x^8\big].
\end{multline*}
For $x\ge\frac12$ (respectively, $x\ge1$), every term is nonnegative and the $S^0$ term is positive. For the remaining cases, write $\operatorname{Re}\eta=\sigma-s$ and $V=(\operatorname{Im}\eta)^2$, and expand $|\eta^kX_\infty|^2-|\eta|^{2k}$ in exact rational arithmetic as a polynomial in $(s,V)$. In each case every coefficient is nonnegative and the constant term is positive, so the difference is positive for $s\ge0$.
\end{proof}

\begin{proof}[Proof of Theorem~\ref{thm:limcontain}]
The equivalence follows from $|X_\infty(\eta)|=|k!\,T_k(z)|/|z|^k$ with $z=-\eta$. The point $z=0$ is immediate. For $k\le14$ it follows from Theorem~\ref{thm:contain}.

\emph{Finite range, $k\le168$.} Let $A_k=10k-\lceil10\sqrt k\rceil$ and $W=A_k+S+iV$ with $S\ge0$ and $V$ real, so that $z=W/10$ covers $\operatorname{Re}z\ge k-\sqrt k$. The polynomial $\big|\sum_{j=0}^k\frac{k!}{j!}10^{k-j}W^j\big|^2-|W|^{2k}$ in $(S,V^2)$ has integer coefficients. An exact computation shows that for every $k\le168$ all of them are nonnegative and the constant term is positive. Three constructions of these polynomials by different recurrences agree for $k\le168$, and a fourth for $k\le100$ (Section~\ref{sec:checks}).

\emph{Analytic range, $k\ge169$.} Let $\rho=\sqrt k\ge13$, $x_0=k-\rho$, $z=x+iy$, and $C=2.85$. Put $g(z)=z^ke^{-z}$, $G(z)=k!\,e^{-z}T_k(z)$, and $Q=G/g=k!\,T_k(z)/z^k$. Then $G'=-g$, so
\[
G(z)=G(x)-i\int_0^yg(x+iu)\,du,\qquad Q(z)=\frac{k!}{g(z)}-z\int_0^1(1-s)^ke^{zs}\,ds .
\]
We show that $G\ne0$ on the strip $x_0\le x\le k$ and that $|Q|>1$ on the line $x=x_0$. Since $T_k$ has no zeros with $|z|>k$ (Enestr\"om--Kakeya) or at $z=k$, $1/Q$ is then holomorphic on the closed disk that $1/z$ makes of $\operatorname{Re}z\ge x_0$, with value $1$ at $1/z=0$ and boundary modulus below $1$ away from the origin in the reciprocal coordinate; by the maximum principle, $|Q|>1$ on the whole half-plane.

\emph{Vertical segment, $0\le y\le C\rho$.} The phase $\phi_x(u)=k\arctan(u/x)-u$ of $g(x+iu)$ is concave in $u\ge0$, and $\phi_x(u)\le\phi_{x_0}(u)$. At the endpoint $u=C\rho$ the bound $\arctan v\le v-v^3/(3(1+v^2))$ gives $\phi_{x_0}(C\rho)\le C$ since $C^2\rho^2\ge3((\rho-1)^2+C^2)$. Thus the phase is at most $C<\pi$ throughout the segment, because at $x=x_0$ the phase increases on this interval since $u^2\le C^2\rho^2\le x_0\rho$. \par If $\phi_x(y)\ge0$, then $\phi_x\ge0$ on $[0,y]$ and $\operatorname{Re}G(z)\ge G(x)>0$. Otherwise, $\arctan v\ge v-v^3/3$ and the inequality $k/x-1<ky^2/(3x^3)$ implied by $\phi_x(y)<0$ give, for $0\le u\le y$, $-ky^3/(3x^3)\le\phi_x(u)\le ky^3/(3x^3)\le C^3\rho^2/(3(\rho-1)^3)<1$, so $\operatorname{Im}G(z)<0$. \par On $x=x_0$ the phase is nonnegative. For $y\le2\rho$, $|g(z)|/g(x_0)\le e^{2\rho^2/(\rho-1)^2}<11$, while $G(x_0)/g(x_0)=\int_0^\infty e^{-s}(1+s/x_0)^kds\ge2(\rho-1)\ge24$, by $\log(1+v)\ge v-v^2/2$, since the integrand is at least $1$ for $s\le2(\rho-1)$. Thus $|Q|\ge\operatorname{Re}G/|g|>1$. For $2\rho\le y\le C\rho$, on $[y-\rho,y]$ the phase lies between $0.9$ and $2.85$, so its sine is at least $0.28$, and $\frac d{du}\log|g(x_0+iu)|\le3.35/\rho$. Hence $\operatorname{Re}G(z)/|g(z)|\ge0.28\rho(1-e^{-3.35})/3.35>1$.

\emph{Tail, $y\ge C\rho$.} Put $v=y/\rho$, $f(s)=(1-s)^ke^{xs}$, $J=\int_0^1f(s)e^{iys}ds$, and $U=(k!/|g(z)|)\,y/|z|$. Stirling's bound gives $k!/g(x)\le k!/g(x_0)<4.5\rho$, and then $U\le4.5\cdot\frac{13}{12}\,v(1+v^2/169)^{-169/2}<0.27$ for $v\ge2.85$, and $U<1/v^2$ for $v\ge4$. \par The function $h=-f'=(k-x+xs)(1-s)^{k-1}e^{xs}$ is nonnegative and unimodal with $\max h<1.01\rho$, so two integrations by parts give $y\operatorname{Im}J\ge1-2.02/v>0.27>U$. Hence $|zJ|>k!/|g(z)|$ and $G(z)\ne0$. On $x=x_0$, $h$ decreases from $\rho$ to $0$ and $y\operatorname{Im}J\ge1-1/v$. For $C\rho\le y\le x_0/3$, this bound gives $|Q|\ge(|z|/y)(y\operatorname{Im}J-U)\ge\sqrt{10}\,(1-1/2.85-0.27)>1$. For $y\ge x_0/3$ (so $v\ge4$), the bound $f''<2\rho^2$ and a third integration by parts give $y\operatorname{Im}J-U>1-5/v^2$, while $1-y/|z|>5/v^2$. Thus again $|Q|>1$.

Here are details of the tail estimates. Write $d=k-x+xs$. The sign of $h'$ is the sign of $k-d^2$. At an interior maximum $d=\rho$ and $(1-s)^{k-1}e^{xs}\le\exp(s-(k-1)s^2/2)\le e^{1/(2(k-1))}$. The endpoints satisfy the same bound for $h/\rho$. Integrating twice gives $y\operatorname{Im}J=1-y^{-1}\int_0^1 f''(s)\sin(ys)\,ds$. The total variation of $h$ is at most twice its maximum and equals $\rho$ at $x=x_0$.

At $x_0$, put $u=(\rho-1)s$. Then $f''=\rho^2(2u+u^2)(1-s)^{k-2}e^{x_0s}$. This second derivative is log-concave on $(0,1)$, vanishes at both ends, and is at most $\rho^2(2u+u^2)e^{-11(2u+u^2)/24}<2\rho^2$. Thus $\int|f'''|<4\rho^2$, which gives the third integration estimate. For $v\ge (\rho-1)/3$, the inequality $1-(1+w)^{-1/2}\ge w/(2(1+w))$, applied to $w=(\rho-1)^2/v^2\le9$, gives $v^2(1-y/|z|)\ge(\rho-1)^2/20>5$. Finally, the Stirling estimate follows from $-\log(1-1/\rho)-1/\rho\le 1/(2\rho(\rho-1))$. Use the increase of $(1+v^2/t)^t$ in $t$ and the decrease of $v^j(1+v^2/169)^{-169/2}$ for $v\ge C$, $j=1,3$, to check the two bounds on $U$ at $C$ and $4$, respectively.
\end{proof}

The analytic constants already hold at $\rho=13$, so the two ranges meet. Theorem~\ref{thm:limcontain} concerns the limit $N\to\infty$ at fixed $k$. That theorem does not by itself give Conjecture~\ref{conj:fcontain} at finite $N$, which would need bounds uniform in $N$.

The value $1-\frac k2$ is the vertical asymptote of $\{|X_\infty|=1\}$. Along $\operatorname{Re}z=a$, with $r=1/|z|$, one has $|X_\infty(-z)|^2=1+k(2a-k+2)r^2+O(r^4)$. On the asymptote $a=\frac{k-2}2$ the next term is $-k(k-1)(k-4)r^4$. This term is positive for $k=2,3$, vanishes for $k=4$, and is negative for $k\ge5$. This sign change explains why the region crosses the asymptote, and why the infimum is below $1-\frac k2$, exactly from $k=5$ on.\par The coefficient method with the lines of Theorem~\ref{thm:contain} already fails at $k=15$ (a coefficient at $S^0V^3$ is negative), so the proof of Theorem~\ref{thm:limcontain} uses the finer scale $\frac1{10}$.

\begin{remark}[The error-function scale]\label{rem:erfc}
The margin in Theorem~\ref{thm:limcontain} has an asymptotic explanation. Newman and Rivlin \cite{NewmanRivlin} proved that $e^{-z}T_k(z)\to\frac12\operatorname{erfc}(u/\sqrt2)$ for $z=k+u\sqrt k$, uniformly for $u$ in compact sets. With Stirling's formula, this limit gives, uniformly on compact $u$-sets,
\[
\frac{X_\infty(-z)}{\sqrt{2\pi k}}=e^{u^2/2}\,\tfrac12\operatorname{erfc}(u/\sqrt2)+o(1),
\]
an additive error, since the limit has zeros. So on this scale the set $\{|X_\infty|<1\}$ shrinks to the points $u=\sqrt2\,w$ with $\operatorname{erfc}(w)=0$. The zeros of $\operatorname{erfc}$ lie in the left half-plane, and the pair with the largest real part is $w_1,\overline{w_1}$, with $w_1\approx-1.35481+1.99147i$. This suggests that the infimum of $\operatorname{Re}\eta$ over the limiting region is $-k+c\sqrt k+o(\sqrt k)$ with $c=-\sqrt2\operatorname{Re}w_1\approx1.9160$, compared with $-k+\sqrt k$ in Theorem~\ref{thm:limcontain}. The estimated values of $(\inf\operatorname{Re}\eta+k)/\sqrt k$ are about $1.79$, $1.84$, $1.88$, $1.90$, and $1.91$ for $k=20$, $40$, $100$, $400$, and $1600$ (\texttt{erfc\_scale.py}). Points with $\operatorname{Re}u\ge-1$ are excluded by Theorem~\ref{thm:limcontain}, and points with $\operatorname{Re}u<-2$ do not compete for the infimum, so a proof needs only a bound $|X_\infty|>1$ for $-2\le\operatorname{Re}u\le-1$ and large $|\operatorname{Im}u|$, uniform in $k$. We have not supplied this bound, so the remark is a heuristic, not a theorem.
\end{remark}

\section{A finite-degree P\'olya criterion and real-part rules}\label{sec:fpolya}

Proposition~\ref{prop:polya} is the limit of an exact statement in every degree. The quotient $Y$ is a polynomial in $1/\lambda$ without constant term after subtracting $1$, so $Y-1$ is a Laplace transform. Write $a_j=\binom mj\binom Nj^{-1}$ and
\begin{equation}\label{eq:laplaceY}
Y(\lambda)-1=\int_0^\infty e^{-\lambda u}g(u)\,du\quad(\operatorname{Re}\lambda>0),\qquad g(u)=\sum_{j=1}^m a_j\frac{u^{j-1}}{(j-1)!},
\end{equation}
since $\int_0^\infty e^{-\lambda u}u^{j-1}du=(j-1)!\,\lambda^{-j}$. Put $r_i=a_{i+2}/a_{i+1}=(m-1-i)/(N-1-i)$ for $0\le i\le m-2$, and $r_{m-1}=r_m=0$.

\begin{theorem}[Finite-degree P\'olya criterion]\label{thm:fpolya}
Let $m,k\ge1$ and $N=m+k$. Put $c^*=0$ if $m=1$, and otherwise
\[
c^*=\frac{m-1}{N-1}+\sqrt{\frac{(m-1)k}{(N-1)^2(N-2)}} .
\]
Then $\operatorname{Re}Y>1$ on the closed half-plane $\{\operatorname{Re}\lambda\ge c^*\}$ (open if $m=1$). In the variable $\eta=N(\lambda-1)$, this half-plane is $\operatorname{Re}\eta\ge\tau_N:=N(c^*-1)$, and $\tau_N\to-(k-\sqrt k)$ as $N\to\infty$ with $k$ fixed.
\end{theorem}

\begin{proof}
For $m=1$, $Y=1+w/N$ and $\operatorname{Re}w>0$ for $\operatorname{Re}\lambda>0$. Let $m\ge2$ and $\lambda=c+it$ with $c\ge c^*$. By \eqref{eq:laplaceY}, $\operatorname{Re}Y-1=\int_0^\infty h(u)\cos(tu)\,du$ with $h=e^{-cu}g$. Since $h$ and $h'$ vanish at infinity, two integrations by parts give, for $t\ne0$,
\[
\int_0^\infty h(u)\cos(tu)\,du=\frac1{t^2}\int_0^\infty h''(u)\,\big(1-\cos(tu)\big)\,du,
\]
and for $t=0$ the integral is $\int_0^\infty h>0$. Now $h''=e^{-cu}(c^2g-2cg'+g'')$, and the coefficient of $u^i/i!$ in $c^2g-2cg'+g''$ is
\[
c^2a_{i+1}-2ca_{i+2}+a_{i+3}=a_{i+1}\big(c^2-2cr_i+r_ir_{i+1}\big)\qquad(0\le i\le m-1,\ a_j=0\text{ for }j>m).
\]
This coefficient is nonnegative once $c$ exceeds the larger root $c_i^*=r_i+\sqrt{r_i(r_i-r_{i+1})}$. With $M=N-1-i$ one has $r_i=1-k/M$ and $r_i-r_{i+1}=k/(M(M-1))$ for $i\le m-2$, so
\[
c_i^*=1-\frac1M\Big(k-\sqrt{\tfrac{k(M-k)}{M-1}}\Big),
\]
which is nondecreasing in $M$ (strictly for $k\ge2$). Hence $\max_ic_i^*=c_0^*=c^*$ (for $m=2$, this value is $2/(k+1)=2r_0$). The case $i=m-1$ gives $c^2a_m\ge0$. So $h''\ge0$, and $h''$ is not identically zero, which makes the integral positive. The limit of $\tau_N$ follows from $N(c^*-1)=-\frac N{N-1}\big(k-\sqrt{k(N-k-1)/(N-2)}\big)$.
\end{proof}

Theorem~\ref{thm:fpolya} is P\'olya's argument \cite{Polya} applied to the exact Laplace density $h$ rather than to its limit in Proposition~\ref{prop:polya}. For $N\ge3$, by the formula for $\tau_N$, a line $\operatorname{Re}\eta=\sigma$ lies in $\{\operatorname{Re}\eta\ge\tau_N\}$ exactly when $k+\frac{N-1}N\sigma\ge\sqrt{k(m-1)/(N-2)}$. The right side is at most $\sqrt k$, with strict inequality for $k>1$. For $m=1$ (in particular for $N=2$) we use $c^*=0$ directly, and the half-plane $\operatorname{Re}\lambda>0$ is open. The criterion is used in this way in Sections~\ref{sec:k1}--\ref{sec:k3}.

Fourier inversion at $u=0$ gives, for every $c>0$ and every real $\sigma$,
\begin{equation}\label{eq:dirichlet}
\int_{-\infty}^{\infty}\big(\operatorname{Re}Y(c+it)-1\big)\,dt=\frac{\pi m}N ,\qquad\int_{-\infty}^{\infty}\operatorname{Re}\Phi_k(\sigma+iy)\,dy=\pi\quad(k\ge1).
\end{equation}
So the margin $\operatorname{Re}Y-1$ has the same total mass on every vertical line; what the criterion controls is its sign.

For larger $k$ we combine Theorem~\ref{thm:fpolya} with a containment line at finite $N$. The quotient $X$ is a polynomial of degree $k$ in $w'=-N/\eta$, so $|X|>1$ on a half-plane $\{\operatorname{Re}\eta\le\sigma\}$ is the positivity of $D=|\eta^kX|^2-|\eta|^{2k}$, a polynomial inequality.

\begin{theorem}[Multiplicities up to eleven]\label{thm:k10}
Let $2\le k\le11$, and let $(a_k,b_k)$ be as in Table~\ref{tab:lines}. Put $\sigma_N=-a_k-b_k/(N-1)$. For every $m\ge1$ and $N=m+k$:
\begin{enumerate}
\item[(a)] $|X|>1$ on $\{\operatorname{Re}\eta\le\sigma_N\}$;
\item[(b)] $\sigma_N\ge\tau_N$, so $\operatorname{Re}Y>1$ on $\{\operatorname{Re}\eta>\sigma_N\}$.
\end{enumerate}
Hence Conjecture~\ref{conj:dual} holds strictly for every polynomial with two distinct critical points one of which has multiplicity at most $11$, in every degree. The critical point of multiplicity $m$ serves when $\operatorname{Re}\eta\le\sigma_N$, and the one of multiplicity $k$ serves otherwise.
\end{theorem}

\begin{table}[ht]
\centering\small
\begin{tabular}{@{}c|cccccccccc@{}}
$k$ & $2$ & $3$ & $4$ & $5$ & $6$ & $7$ & $8$ & $9$ & $10$ & $11$\\\hline
$a_k$ & $\frac12$ & $\frac65$ & $2$ & $\frac{27}{10}$ & $\frac72$ & $\frac{43}{10}$ & $\frac{51}{10}$ & $\frac{59}{10}$ & $\frac{34}5$ & $\frac{38}5$\\
$b_k$ & $0$ & $\frac12$ & $2$ & $4$ & $\frac{13}2$ & $\frac{19}2$ & $12$ & $14$ & $17$ & $27$\\
monomials of $D$ & $30$ & $94$ & $210$ & $395$ & $665$ & $1036$ & $1524$ & $2145$ & $2915$ & $3850$
\end{tabular}
\caption{Containment lines $\sigma_N=-a_k-b_k/(N-1)$ in Theorem~\ref{thm:k10}, with the size of the certificate polynomial.}
\label{tab:lines}
\end{table}

\begin{proof}
(b) By the formula for $\tau_N$, $\sigma_N\ge\tau_N$ is equivalent to $L_N:=k-a_k+(a_k-b_k)/N\ge0$ and $L_N^2\ge k(N-k-1)/(N-2)$. We check this in exact arithmetic for $k+2\le N<k+10^4$. For larger $N$ it follows from $(k-a_k-|a_k-b_k|10^{-4})^2\ge k$, since the right side is less than $k$. For $N=k+1$ ($m=1$), $\tau_N=-N<\sigma_N$.

(a) Write $N=k+1+M$ with $M\ge0$, $2(N-1)\operatorname{Re}\eta=-2a_k(N-1)-2b_k-S$ with $S\ge0$, and $V=(2(N-1)\operatorname{Im}\eta)^2$. Then $\widetilde D=(2(N-1))^{2k}\prod_{i=1}^{k-1}(N-i)^2\,D$ is a polynomial in $(M,S,V)$ with rational coefficients, computed exactly. This polynomial has the sign of $D$. Group the polynomial by powers of $S$: $\widetilde D=\sum_sS^sD_s(V)$. For each $s$, every coefficient of $D_s$ is nonnegative for all integers $M\ge0$, except for isolated powers $V^v$ whose neighbors $V^{v\pm1}$ have nonnegative coefficients. Whenever such a coefficient $c_v$ is negative, its neighbors dominate that coefficient: $c_v^2\le4\alpha\beta\,c_{v-1}c_{v+1}$, with weights $\alpha,\beta\in\{\frac12,1\}$ that split each neighbor among the negative coefficients using it, and strictly for $s=0$. Then $D_s(V)\ge0$ for $V\ge0$, and $D_0(V)>0$. The domination inequalities are polynomial in $M$. We verify them exactly for $M<40$, and for $M\ge40$ by the nonnegativity of all coefficients after the substitution $M=40+t$. Hence $\widetilde D>0$, so $D>0$.
\end{proof}

For the dual conjecture itself the roles of the two critical points are interchangeable, so for a pair with $\min(m,k)=k$ it suffices to treat $m\ge k$. With this restriction (the substitution $M=k-1+M'$ in the certificate, and $N\ge2k$ in part (b)) the same method goes further.

\begin{theorem}[Multiplicities up to sixteen]\label{thm:k16}
For $12\le k\le16$, $m\ge k$, and $\sigma_N=-a_k-b_k/(N-1)$ with
\begin{center}\small
\begin{tabular}{@{}c|ccccc@{}}
$k$ & $12$ & $13$ & $14$ & $15$ & $16$\\\hline
$a_k$ & $\frac{34}5$ & $\frac{15}2$ & $\frac{83}{10}$ & $\frac{91}{10}$ & $\frac{99}{10}$\\
$b_k$ & $48$ & $\frac{121}2$ & $\frac{133}2$ & $\frac{147}2$ & $\frac{163}2$\\
monomials of $D$ & $4966$ & $6279$ & $7805$ & $9560$ & $11560$
\end{tabular}
\end{center}
statements (a) and (b) of Theorem~\ref{thm:k10} hold. Consequently, Conjecture~\ref{conj:dual} holds strictly in every degree for every polynomial with two distinct critical points one of which has multiplicity at most $16$.
\end{theorem}

The proof is that of Theorem~\ref{thm:k10}. In the search starting at $k=17$ the coefficients of $D_0$ at $V^1$ and $V^2$ can be negative together for small admissible $m$, so the neighbor domination no longer applies. P\'olya's positivity theorem \cite{Polya1928} removes this obstruction: if a polynomial $p$ is positive on $[0,\infty)$ with positive first and last coefficients, then $(1+V)^rp(V)$ has positive coefficients for all large $r$. Applied after the scaling $V=\Lambda W$, this theorem gives an exact certificate that is uniform in $m$.

\begin{theorem}[Multiplicities up to 39]\label{thm:kK}
For $17\le k\le39$, $m\ge k$, and the constant lines $\sigma_N=-a_k$ with
\begin{center}\footnotesize\setlength{\tabcolsep}{3pt}
\begin{tabular}{@{}c|cccccccccccc@{}}
$k$ & $17$ & $18$ & $19$ & $20$ & $21$ & $22$ & $23$ & $24$ & $25$ & $26$ & $27$ & $28$\\\hline
$a_k$ & $\frac{64}{5}$ & $\frac{137}{10}$ & $\frac{73}{5}$ & $\frac{31}{2}$ & $\frac{82}{5}$ & $\frac{173}{10}$ & $\frac{91}{5}$ & $\frac{189}{10}$ & $\frac{199}{10}$ & $\frac{104}{5}$ & $\frac{109}{5}$ & $\frac{227}{10}$\\
$r$ & $9$ & $21$ & $10$ & $13$ & $10$ & $25$ & $11$ & $20$ & $18$ & $15$ & $15$ & $19$
\end{tabular}

\smallskip
\begin{tabular}{@{}c|ccccccccccc@{}}
$k$ & $29$ & $30$ & $31$ & $32$ & $33$ & $34$ & $35$ & $36$ & $37$ & $38$ & $39$\\\hline
$a_k$ & $\frac{118}{5}$ & $\frac{49}{2}$ & $\frac{127}{5}$ & $\frac{263}{10}$ & $\frac{136}{5}$ & $\frac{281}{10}$ & $\frac{289}{10}$ & $\frac{299}{10}$ & $\frac{309}{10}$ & $\frac{159}{5}$ & $\frac{327}{10}$\\
$r$ & $16$ & $15$ & $17$ & $20$ & $18$ & $22$ & $26$ & $23$ & $23$ & $21$ & $24$
\end{tabular}
\end{center}
statements (a) and (b) of Theorem~\ref{thm:k10} hold. Consequently, Conjecture~\ref{conj:dual} holds strictly in every degree for every polynomial with two distinct critical points one of which has multiplicity at most $39$.
\end{theorem}

\begin{proof}
Part (b) is checked as before. For (a), build $\widetilde D$ and its groups $D_s$ as in Theorem~\ref{thm:k10}, with $M=k-1+M'$, but with the least common denominator $L$ of $a_k$ and $b_k$ in place of $2$ in the scaling, so that $V=(L(N-1)\operatorname{Im}\eta)^2$. Groups that pass the neighbor domination are handled as before. For the others, put $\Lambda=4T(N-1)^2$ with $T\in\{300,1000\}$, a polynomial in $M'$, and expand $(\Lambda+V)^rD_s(V)$. These groups are $s=0$ for every $k$, $s=1$ for every $k$ except $17$ and $18$, and $s=2$ for $k=35$, $36$, $38$, and $39$; the log \texttt{polya\_all\_log.txt} lists each group with its multiplier. Every coefficient is a polynomial in $M'$. We check that each coefficient is nonnegative exactly for $M'<40$, and for $M'\ge40$ by the nonnegativity of its coefficients after $M'=40+t$. For $s=0$ the constant coefficient $\Lambda^rD_0(0)$ is positive. Since $\Lambda+V>0$, this positivity gives $D_s(V)\ge0$ for $V\ge0$, with $D_0>0$, and hence $\widetilde D>0$. The row $r$ of the table is the largest multiplier exponent used.
\end{proof}

The computation was stopped at $k=39$, where the certificate polynomial has $161980$ monomials. No conclusion for larger $k$ follows from this cutoff.

For the conclusion of Theorem~\ref{thm:kall} below, the restriction $m\ge k$ in Theorems~\ref{thm:k16} and \ref{thm:kK} can be removed. For $m<k$ there are only finitely many degrees, and each pair can be certified on its own.

\begin{theorem}[Containment for multiplicities up to 39]\label{thm:kall}
For every $k\le39$ and every $m\ge1$, $|X|\le1$ implies $\operatorname{Re}\eta>\tau_N$. Hence $\operatorname{Re}Y>1$ wherever $|X|\le1$, and the critical point of multiplicity $k$ serves by its real part wherever the other one fails.
\end{theorem}

\begin{proof}
For $k=1$, Lemma~\ref{lem:disk} gives $\operatorname{Re}\eta\ge\frac12>\tau_N$ when $|X|\le1$. For $2\le k\le11$, this containment is Theorem~\ref{thm:k10}, and for $12\le k\le39$ with $m\ge k$, the containment is Theorems~\ref{thm:k16} and \ref{thm:kK}. For $m=1$, $\tau_N=-N$ is the line $\operatorname{Re}\lambda=0$, and Theorem~\ref{thm:full} gives $|X|>1$ on $\operatorname{Re}\lambda\le1/N$. There remain the pairs with $12\le k\le39$ and $2\le m<k$. The check below treats all $703$ pairs with $2\le m<k\le39$. For each pair let $x=\lfloor100N(1-c^*)\rfloor$, so that the line $\operatorname{Re}\eta=-x/100$ lies in $\{\operatorname{Re}\eta\ge\tau_N\}$. The integer inequalities that show this containment are checked exactly. Put $W=-100\eta=x+S+iy$ and
\[
Q(W)=\sum_{j=0}^k(k)_j\,(N-j)_{k-j}\,(100N)^jW^{k-j},\qquad (x)_j=x(x-1)\cdots(x-j+1),
\]
so that $|X|=|Q(W)|/\big((N)_k|W|^k\big)$. Then $|Q(W)|^2-(N)_k^2|W|^{2k}$ is a polynomial in $S$ and $V=y^2$ with integer coefficients. Grouped by powers of $S$, each coefficient polynomial in $V$ is certified nonnegative on $[0,\infty)$, and the one at $S^0$ positive, by its coefficients or by exact recursive subdivision (the substitutions $V\mapsto1+2V$ and its reciprocal). Hence $|X|>1$ on $\operatorname{Re}\eta\le-x/100$ (\texttt{extend\_real.py}). The last statement follows from Theorem~\ref{thm:fpolya}, with the open half-plane $\operatorname{Re}\lambda>0$ when $m=1$.
\end{proof}

The two P\'olya criteria also give a statement for all multiplicities at once. Applying Theorem~\ref{thm:fpolya} to $X$, with the roles of the critical points exchanged ($\lambda\mapsto1-\lambda$, $m\leftrightarrow k$), gives $\operatorname{Re}X>1$ on $\operatorname{Re}\lambda\le1-c^*(k,m)$, with a strict half-plane condition if $k=1$.

\begin{corollary}[A thin strip]\label{cor:strip}
For all $m,k\ge1$, Conjecture~\ref{conj:dual} holds strictly at every base point outside the vertical strip $1-c^*(k,m)<\operatorname{Re}\lambda<c^*(m,k)$, and at every real base point. For $N\ge3$ the strip has width
\[
c^*(m,k)+c^*(k,m)-1=\frac{\sqrt{(m-1)k}+\sqrt{(k-1)m}-\sqrt{N-2}}{(N-1)\sqrt{N-2}}\le\frac{2\sqrt{mk}}{(N-1)\sqrt{N-2}},
\]
asymptotic for balanced splits to twice the standard deviation of the beta law $p_{m,k}$, and the strip is empty for $k=1$ or $m=1$. By Theorem~\ref{thm:local}, the dual conjecture also holds for $|\lambda|\ge100$. So for two critical points the conjecture is reduced to the bounded part $|\lambda|<100$ of this strip, off the real axis.
\end{corollary}

\begin{proof}
Outside the strip one of the two P\'olya criteria applies. Real base points outside $[0,1]$ lie outside the strip, since $0\le1-c^*(k,m)$ and $c^*(m,k)\le1$ (strictly for $m,k\ge2$; when $m=1$ or $k=1$ the strip is empty, and for $m=k=1$, $c^*(1,1)=0$). For $m=1$ and $k\ge2$, Theorem~\ref{thm:fpolya} gives $\operatorname{Re}Y>1$ on the open half-plane $\operatorname{Re}\lambda>0$, and with the roles exchanged, the theorem gives $\operatorname{Re}X>1$ on the closed half-plane $\operatorname{Re}\lambda\le1-c^*(k,1)=0$, so the line $\operatorname{Re}\lambda=0$ is covered. The case $k=1$ is symmetric. For $\lambda\in(0,1)$, \eqref{eq:segment} gives $A\ge\frac1{m+1}$, so $|X|=nA\ge\frac n{m+1}>1$.
\end{proof}

The certificate cannot be pushed to the limit containment lines of Theorem~\ref{thm:contain}, because at small $N$ the region $\{|X|<1\}$ reaches further left: for $k=5$ the infimum of $\operatorname{Re}\eta$ over the region moves from about $-2.636$ at $N=7$ to about $-1.547$ at $N=200$. The lines $\sigma_N$ follow this drift through the term $b_k/(N-1)$, while the P\'olya threshold $\tau_N$ lies further left still at small $N$. The sampled gaps between the leftmost point of $\{|X|\le1\}$ and $\tau_N$ are positive for all $k\le30$ and $m\le40$ (and $m=80,160$) (\texttt{fcontain\_scan.py}). These scans do not certify a uniform lower bound. In the limit the window persists for all $k$ (Section~\ref{sec:limit}), and Remark~\ref{rem:erfc} gives its asymptotic width, $(\sqrt2|\operatorname{Re}w_1|-1)\sqrt k$ to leading order. These real-part rules suggest the following statement, which is stronger than what the dual conjecture needs (Section~\ref{sec:full}).

\begin{conjecture}[Finite-degree containment]\label{conj:fcontain}
For all $m,k\ge1$, $|X|\le1$ implies $\operatorname{Re}\eta>\tau_N$.
\end{conjecture}

By Theorem~\ref{thm:fpolya}, Conjecture~\ref{conj:fcontain} would give a real-part rule for which critical point serves. This conjecture is proved here for $k\le39$ and all $m$ (Theorem~\ref{thm:kall}), and in the limit $N\to\infty$ for all $k$ (Theorem~\ref{thm:limcontain}).

\section{The dual conjecture for all multiplicities}\label{sec:full}
Conjecture~\ref{conj:fcontain} asks more than the dual conjecture needs. Comparing moduli instead of real parts, one line suffices: the vertical line through the maximum $\alpha=m/N$ of $f$ on $[0,1]$. On that line both critical points serve, and a probabilistic form of $X$ proves the needed inequality for all multiplicities.

\begin{theorem}[Barycentric line reduction]\label{thm:line}
Let $m,k\ge1$ and $\alpha=m/N$. If $|X(\alpha+it)|>1$ for every real $t$, then $|X(\lambda)|>1$ for every $\lambda$ with $\operatorname{Re}\lambda\le\alpha$. Consequently, if both
\begin{equation}\label{eq:line}
|X_{m,k}(\tfrac mN+it)|>1\quad\text{and}\quad|X_{k,m}(\tfrac kN+it)|>1\qquad\text{for all }t\in\mathbb R
\end{equation}
hold, then Conjecture~\ref{conj:dual} holds strictly for every polynomial with critical points of multiplicities $m$ and $k$. Here $X_{m,k}$ denotes the quotient $X$ for the multiplicities $(m,k)$, and $X_{k,m}(1-\lambda)=Y_{m,k}(\lambda)$.
\end{theorem}

\begin{proof}
Put $q=k/N=1-\alpha$. The half-plane $\operatorname{Re}\lambda<\alpha$ is $\operatorname{Re}(1-\lambda)>q$, and $w'=1/(1-\lambda)$ maps this half-plane onto the open disk $D=\{|w'-\frac1{2q}|<\frac1{2q}\}$; the line $\operatorname{Re}\lambda=\alpha$ goes to $\partial D\setminus\{0\}$, and $\lambda=\infty$ to $w'=0$. On $\overline D$, $X=p_k(w')$ is a polynomial with positive coefficients $b_j=\binom kj\binom Nj^{-1}$. The ratios $b_j/b_{j+1}=(N-j)/(k-j)$ are at least $N/k$, so by the Enestr\"om--Kakeya theorem every zero of $p_k$ satisfies $|w'|\ge N/k=1/q$. In $\overline D$, this inequality holds only at $w'=1/q$, where $p_k(1/q)>0$. So $p_k$ has no zeros on $\overline D$, and by the minimum modulus principle $|p_k|$ attains its minimum over $\overline D$ only on $\partial D$. On $\partial D$, $|p_k|>1$ by hypothesis except at $w'=0$, where $p_k=1$. Hence $|X|>1$ on $\operatorname{Re}\lambda\le\alpha$. For the second statement, apply this to $(m,k)$ for $\operatorname{Re}\lambda\le m/N$, and to $(k,m)$ at the point $1-\lambda$ for $\operatorname{Re}\lambda>m/N$, using $Y_{m,k}(\lambda)=X_{k,m}(1-\lambda)$ and $\operatorname{Re}(1-\lambda)<k/N$.
\end{proof}

In the variable $z=qw'=q/(1-\lambda)$, the half-plane $\operatorname{Re}\lambda\le\alpha$ becomes the closed disk $|z-\frac12|\le\frac12$ without $z=0$, and
\begin{equation}\label{eq:Fz}
X=F(z)=\sum_{j=0}^ku_jz^j,\qquad u_j=q^{-j}\binom kj\binom Nj^{-1},\qquad u_{k+1}=0,
\end{equation}
with $u_0=u_1=1$. Put $H^2=kN/m$. Since $u_{j+1}/u_j=(k-j)N/(k(N-j))$, one has, for $1\le j\le k$ (including $j=k$),
\begin{equation}\label{eq:urec}
u_j-u_{j+1}=\frac{j\,u_j}{H^2(1-j/N)} .
\end{equation}
So $u_1\ge u_2\ge\dots\ge u_{k+1}=0$, and $\Pr(L=\ell)=u_{\ell-1}-u_\ell$, $2\le\ell\le k+1$, is a probability law on $\{2,\dots,k+1\}$. Abel summation gives
\begin{equation}\label{eq:abel}
(1-z)F(z)=1-\E z^L .
\end{equation}
In particular $F$ has no zeros in $|z|<1$.

\begin{theorem}[The dual conjecture for two critical points]\label{thm:full}
Let $m,k\ge1$ and $\alpha=m/N$. Then $|X|>1$ for every $\lambda\ne0$ with $\operatorname{Re}\lambda\le\alpha$, and $|Y|>1$ for every $\lambda\ne1$ with $\operatorname{Re}\lambda\ge\alpha$. Consequently, Conjecture~\ref{conj:dual} holds strictly at every noncritical base point of every polynomial with exactly two distinct critical points.
\end{theorem}

So the critical point at $0$ serves on the half-plane $\operatorname{Re}\lambda\le m/N$, the critical point at $1$ serves on $\operatorname{Re}\lambda\ge m/N$, and both serve on the barycentric line. The dividing line lies nearer the critical point of smaller multiplicity. The bound is sharp as $|\lambda|\to\infty$ (Theorem~\ref{thm:local}).

\begin{proof}
By Theorem~\ref{thm:line}, applied to $(m,k)$ and to $(k,m)$, it suffices to prove $|F|>1$ on the circle $|z-\frac12|=\frac12$, $z\ne0$. By symmetry take $\lambda=\alpha+it$ with $t\ge0$. Then $z=\cos\theta\,e^{i\theta}$ with $\theta=\arctan(t/q)\in[0,\frac\pi2)$, and $|1-z|=\sin\theta$. At $\theta=0$, $F(1)>1$. Write $r=\cos\theta$, $s=\sin\theta$, and $D_\ell=1-r^\ell\cos(\ell\theta)=\operatorname{Re}(1-z^\ell)$. By \eqref{eq:abel}, $|F(z)|\ge\E D_L/s$, so it suffices to prove $\E D_L>s$.

\emph{Small angles, $0<\theta\le1/H$.} Since $1-\cos^j\theta\le j\theta^2/2$ and $1-\cos(j\theta)\le j^2\theta^2/2$, and $ab\ge a+b-1$ for $a,b\le1$, we have $\operatorname{Re}z^j\ge1-\frac12j(j+1)\theta^2$. Put $A=\sum_{j=1}^ku_j\ge1$. Telescoping \eqref{eq:urec} gives
\[
\sum_{j=1}^kj(j+1)u_j=H^2\sum_{j=1}^k(j+1)\Big(1-\frac jN\Big)(u_j-u_{j+1})<H^2\sum_{j=1}^k(j+1)(u_j-u_{j+1})=H^2(1+A).
\]
Hence $\operatorname{Re}F(z)>1+A-\frac12\theta^2H^2(1+A)\ge\frac{1+A}2\ge1$.

\emph{Large angles, $\frac25\le\theta<\frac\pi2$.} We show $D_\ell>s$ for every $\ell\ge2$. If $\cos(\ell\theta)\le0$, then $D_\ell\ge1>s$. If $\ell\theta\le\frac\pi2$, then $D_\ell\ge1-r^2\cos2\theta=3s^2-2s^4$, and $3s^2-2s^4-s=s(1-s)(2s^2+2s-1)>0$ because $s\ge\sin\frac25>0.38$. Otherwise $\ell\theta\ge\frac{3\pi}2$. Since $\log\cos\theta\le-\theta^2/2$, $r^{\ell-2}\le e^{-(\ell-2)\theta^2/2}\le e^{-(3\pi/4-\theta)\theta}<e^{-\theta}\le(1+s)^{-1}$ for $\theta\le\frac\pi4$, while for $\theta>\frac\pi4$, $\ell\ge4$ and $r^{\ell-2}\le r^2<\frac12$. In both cases $r^\ell<r^2/(1+s)=1-s$, so $D_\ell>s$.

\emph{Intermediate angles, $1/H<\theta<\frac25$.} We show $\E D_L\ge\theta(\frac32-B)$ with $B<\frac12$ defined below, so that $\E D_L>\theta\ge s$. First, for every $\ell\ge2$,
\begin{equation}\label{eq:Dlow}
D_\ell\ge\min\{b\ell^2\theta^2,\tfrac32\theta\},\qquad b=\tfrac25,
\end{equation}
and $b=\frac9{20}$ may be used when $\theta\le\frac3{20}$. Indeed, if $\ell\theta\ge\frac{3\pi}2$, then $D_\ell\ge1-r^\ell\ge1-e^{-3\pi\theta/4}\ge\frac32\theta$ by concavity and the value at $\theta=\frac25$. If $\frac\pi2\le\ell\theta\le\frac{3\pi}2$, then $D_\ell\ge1$. If $\ell\theta<\frac\pi2$, then $D_\ell\ge1-\cos(\ell\theta)\ge4\ell^2\theta^2/\pi^2>\frac25\ell^2\theta^2$. For $\theta\le\frac3{20}$ put $u_0=\sqrt{10\theta/3}\le2^{-1/2}$. If $u=\ell\theta\le u_0$, then $1-\cos u\ge\frac{u^2}2-\frac{u^4}{24}\ge\frac9{20}u^2$. If $u_0<u<\frac\pi2$, then $1-\cos u\ge1-\cos u_0\ge\frac9{20}u_0^2=\frac32\theta$. Next, since $H^2=kN/m<N^2$ and $\theta>1/H$, \eqref{eq:urec} and $u_{\ell-1}\le1$ give
\[
\Pr(L=\ell)\le\frac{(\ell-1)/H^2}{1-(\ell-1)/N}\le\frac{(\ell-1)\theta^2}{1-(\ell-1)\theta}\qquad\text{if }(\ell-1)\theta<1.
\]
Writing $[v]_+=\max(v,0)$, \eqref{eq:Dlow} gives $\E D_L\ge\frac32\theta-\sum_\ell\Pr(L=\ell)[\frac32\theta-b\ell^2\theta^2]_+\ge\theta(\frac32-B)$ with
\[
B=\sum_{\ell\ge2}\frac{(\ell-1)\theta^2}{1-(\ell-1)\theta}\Big[\frac32-b\ell^2\theta\Big]_+,
\]
where only terms with a positive bracket are included. For these, $(\ell-1)\theta<1$ as shown below.

If $\theta\le\frac3{20}$, take $b=\frac9{20}$. For an included term, $(\ell-1)\theta<\sqrt{10\theta/3}-\theta\le2^{-1/2}-\frac3{20}<\frac35$, so the denominator exceeds $\frac25$. On $[\ell-1,\ell]$ the function $x[\frac32-b\theta x^2]_+$ is at least $(\ell-1)[\frac32-b\theta\ell^2]_+$, so
\[
B\le\frac{5\theta^2}2\int_0^\infty x\Big[\frac32-\frac{9\theta}{20}x^2\Big]_+dx=\frac{25}8\theta\le\frac{15}{32}<\frac12 .
\]
If $\frac3{20}<\theta<\frac25$, take $b=\frac25$; only $\ell=2,3,4$ contribute. The term for $\ell=2$ is $\theta^2(\frac32-\frac85\theta)/(1-\theta)<0.23$, since the derivative has the sign of $30-63\theta+32\theta^2>0$ on this interval. The term $\ell=3$ is at most $\frac15$, because $\frac15(1-2\theta)-2\theta^2(\frac32-\frac{18}5\theta)=\frac15(3\theta-1)^2(4\theta+1)\ge0$. The term $\ell=4$ occurs only for $\theta<h=\frac{15}{64}$. This term is at most $\frac{9h^2/2}{1-3h}\max_{0\le x\le1}x^2(1-x)=\frac{9h^2/2}{1-3h}\cdot\frac4{27}<0.13$, and in that range the term $\ell=2$ is below $\frac32h^2/(1-h)<0.11$. So $B\le0.43$ or $B\le0.44$, and $B<\frac12$ in all cases.

This bound on $B$ proves $|X|>1$ on $\operatorname{Re}\lambda\le\alpha$. Exchanging $m$ and $k$ and replacing $\lambda$ by $1-\lambda$ gives $|Y|>1$ on $\operatorname{Re}\lambda\ge\alpha$.
\end{proof}

The proof uses no computation and is independent of the P\'olya certificates of Section~\ref{sec:fpolya} and of the claimed general proof \cite{ZhangDual}. Theorem~\ref{thm:full} does not establish the stronger containment in Conjecture~\ref{conj:fcontain}.

The same method, with one exact computation for small $k$, gives a quantitative form with the sharp constant.

\begin{theorem}[Quantitative form]\label{thm:sharp}
Let $\kappa_*=\sqrt2-1$. For all $m,k\ge1$, $|F(z)|\ge|1+\kappa_*z|$ on the closed disk $|z-\frac12|\le\frac12$. Consequently, with $q=k/N$ and $\alpha=m/N$,
\[
|X(\lambda)|^2\ \ge\ 1+\frac{q^2}{|1-\lambda|^2}\quad(\operatorname{Re}\lambda\le\alpha,\ \lambda\ne0),\qquad |Y(\lambda)|^2\ \ge\ 1+\frac{\alpha^2}{|\lambda|^2}\quad(\operatorname{Re}\lambda\ge\alpha,\ \lambda\ne1).
\]
In particular, with $w=1/\lambda$ and $\rho=|w|$, $\max(|X|,|Y|)^2-1\ge\min(m,k)^2\rho^2/(N^2(1+\rho)^2)$. No constant larger than $\kappa_*$ works for all $(m,k)$.
\end{theorem}

\begin{proof}
On the boundary $z=r e^{i\theta}$ with $r=\cos\theta$ we have $|1+\kappa_*z|^2=1+(2\kappa_*+\kappa_*^2)r^2=1+r^2$, because $2\kappa_*+\kappa_*^2=1$. The function $F/(1+\kappa_*z)$ is holomorphic and zero-free on the closed disk $|z-\frac12|\le\frac12$ (by \eqref{eq:abel}, and $F(1)>1$) and equals $1$ at $z=0$, so by the minimum modulus principle it suffices to prove $|F|^2\ge1+r^2$ on the circle. Inside the disk $|1+\kappa_*z|^2\ge1+(2\kappa_*+\kappa_*^2)|z|^2$ since $\operatorname{Re}z\ge|z|^2$, and $z=q/(1-\lambda)$; this inequality gives the bound for $X$, and that for $Y$ follows by exchanging $m$ and $k$. For the last bound use $|1-\lambda|\le1+|\lambda|$ when $\operatorname{Re}\lambda\le\alpha$. For sharpness, the expansion $|F|^2=1+(3-2u_2)r^2+O(r^4)$ as $r\to0$ forces $2\kappa+\kappa^2\le3-2u_2$, and $u_2\to1$ as $k\to\infty$.

\emph{Small multiplicities, $k\le7$.} Put $N=k+1+M$ and $z=(1-it)^{-1}$, which traces the circle, and let $B=C(1-it)^kF(z)$ with $C=k^k\prod_{j=1}^{k-1}(N-j)$, a polynomial in $t$ whose coefficients are integer polynomials in $M$. Since $|z|^2=1/(1+t^2)$, the claim is $(1+t^2)^e\big(|B|^2-C^2(2+t^2)(1+t^2)^{k-1}\big)\ge0$. With $e=0$ for $k\le5$ and $e=1$ for $k=6,7$, the exact expansion in $M$ and $t^2$ has no negative coefficients and a positive constant term.

\emph{Small angles, $k\ge8$ and $\theta\le1/H$.} The proof of Theorem~\ref{thm:full} gives $\operatorname{Re}F\ge\frac12(1+\sum_ju_j)$, and $1+u_1+u_2+u_3\ge2+\frac78+\frac{42}{64}>2\sqrt2$, while $|1+\kappa_*z|\le\sqrt2$.

\emph{Reduction.} For the remaining angles write $p_\ell=\Pr(L=\ell)=u_{\ell-1}-u_\ell$ and $D_\ell=1-r^\ell\cos(\ell\theta)$. By \eqref{eq:abel}, $s|F|\ge\sum_\ell p_\ell D_\ell$ with $s=\sin\theta$, so it suffices to prove $\sum_\ell p_\ell D_\ell\ge s\sqrt{1+r^2}=\sqrt{1-r^4}$. With $j=\ell-1$, $p_\ell=ju_jm/(k(N-j))\le j/k$, and $p_\ell\le j\theta^2/(1-j/N)$ when $\theta>1/H$.

\emph{Intermediate angles, $1/H<\theta<0.55$.} The three ranges of $\ell\theta$ in the proof of \eqref{eq:Dlow} give $D_\ell\ge\min\{\frac25\ell^2\theta^2,\,1-e^{-3\pi\theta/4}\}$. For $\theta\le0.05$ the second entry is at least $2\theta$, a term below this threshold has $\ell^2\theta<5$, hence $j\theta<\sqrt{5\theta}\le\frac12$, and then $p_\ell\le2j\theta^2$ because $1/N<\theta$. Bounding the deficit on each interval $[\ell-1,\ell]$ by an integral gives
\[
\sum_\ell p_\ell D_\ell\ \ge\ 2\theta-2\theta^2\int_0^\infty x\big[2\theta-\tfrac25x^2\theta^2\big]_+dx\ =\ 2\theta-5\theta^2\ >\ \sqrt2\,\theta\ \ge\ s\sqrt{1+r^2}.
\]
For $0.05\le\theta\le0.55$ we use $500$ cells $[a,b]=[\frac i{1000},\frac{i+1}{1000}]$, $50\le i<550$. On each, $h=\sum_{j=1}^{10}(-1)^{j+1}(471a/200)^j/j!$, a Taylor polynomial of $1-e^{-x}$ truncated after an even degree, satisfies $h\le1-e^{-3\pi\theta/4}$ because $\frac{471}{200}<\frac{3\pi}4$, and $S=b-b^3/6+b^5/120\ge\sin\theta$. The rational number
\[
W=h-\sum_{\ell=2}^{10}j\min\Big\{\frac18,\frac{b^2}{1-j\min(b,\frac19)}\Big\}\big[h-\tfrac25\ell^2a^2\big]_+,\qquad j=\ell-1,
\]
is a lower bound for $\sum_\ell p_\ell D_\ell$ (brackets that vanish are skipped, $1/N\le\min(b,\frac19)$, and a positive bracket forces $\ell\le10$). An exact check gives $W>0$ and $W^2>S^2(2-S^2)\ge s^2(1+r^2)$ on every cell.

\emph{Large angles, $\theta\ge0.55$.} It suffices that $\sum_\ell p_\ell r^\ell\cos(\ell\theta)\le\frac12r^4$, because $1-\frac12r^4\ge\sqrt{1-r^4}$. We show that each term with $\ell\ge5$, and the sum of the terms with $\ell=2,3,4$, is at most $\frac12r^4$ times the corresponding sum of the $p_\ell$. For $\ell\ge9$, $r^{\ell-4}\le\cos^5(0.55)<\frac12$. For $\ell=5,\dots,8$ a positive cosine requires $\ell\theta\ge\frac{3\pi}2$. For $\ell=6,8$ use $\cos^{\ell-4}(3\pi/(2\ell))\le\frac12$. For $\ell=5$ split at $\frac\pi3$: before it $\cos(5\theta)\le\frac12$, and after it $r\le\frac12$. For $\ell=7$ split at $0.75$: before it $r^3\le0.83$ and $\cos(7\theta)\le0.52$, and after it $r^3<0.4$. For $\ell=3$ the cosine is nonpositive. The term $\ell=2$ exceeds its allowance only when $r^2>\frac23$, hence only when $\theta<0.6155$. There $1.5r^2-1<0.10$, $\cos(3\theta)<-0.078$, and $p_3/p_2=2(k-1)N/(k(N-2))\ge\frac74$, so the term $\ell=3$ absorbs the excess. The cosine for $\ell=4$ is positive only for $\theta>\frac{3\pi}8$, where $p_4/p_2\le3(N-1)/(N-3)\le4$ and $4r^2<0.59<-\cos(2\theta)$, so the term $\ell=2$ absorbs the excess. These two regimes are disjoint.
\end{proof}

The finite parts of the proof, the certificates for $k\le7$ and the $500$ rational cells, are exact (\texttt{sharp.py}). The order in the height is sharp: on the barycentric line $|X(\alpha+it)|-1\sim(\frac32-u_2)q^2/t^2$ as $t\to\infty$.

\section{Beyond two critical points}\label{sec:beyond}
Theorem~\ref{thm:full} extends, through the Grace--Walsh--Szeg\H{o} coincidence theorem, to a local criterion for arbitrary polynomials, and the theorem suggests a precise rule for critical points on a line. In this section $P$ has degree $n=N+1$ and at least two distinct critical points, otherwise arbitrary. Fix a noncritical base point $a$ and a critical point $\zeta$ of multiplicity $m$, put $s=N-m$, and list the other critical points with multiplicity as $\zeta_1,\dots,\zeta_s$. Put
\[
D_\zeta(a)=\frac{n\,(P(a)-P(\zeta))}{(a-\zeta)P'(a)},\qquad q_j=\frac{\zeta_j-\zeta}{\zeta_j-a}.
\]
Then \eqref{eq:dual} holds with $c=\zeta$ exactly when $|D_\zeta(a)|\ge1$. Writing $P(a)-P(\zeta)$ as the integral of $P'$ over the segment $[\zeta,a]$ and using $(\zeta+t(a-\zeta)-\zeta_j)/(a-\zeta_j)=t+(1-t)q_j$, the beta integral gives
\begin{equation}\label{eq:Dsym}
D_\zeta(a)=n\int_0^1t^m\prod_{j=1}^s\big(t+(1-t)q_j\big)\,dt=\sum_{h=0}^s\frac{e_h(q_1,\dots,q_s)}{\binom Nh},
\end{equation}
where $e_h$ is the elementary symmetric polynomial. When all $\zeta_j$ coincide, $q_j=1/(1-\lambda)$ in the coordinates of Section~\ref{sec:reform}, and \eqref{eq:Dsym} is the quotient $X$ for the multiplicities $(m,s)$.

\subsection*{A half-plane criterion for arbitrary configurations}
For $m,s\ge1$ let $\sigma^*(m,s)$ be the supremum of the numbers $\sigma$ such that $|X_{m,s}(\lambda)|>1$ for all $\lambda\notin\{0,1\}$ with $\operatorname{Re}\lambda\le\sigma$. By Theorem~\ref{thm:full}, $\sigma^*(m,s)\ge m/N$.

\begin{theorem}[Walsh reduction]\label{thm:walsh}
Let $\sigma$ be a number with $|X_{m,s}(\lambda)|>1$ for all $\lambda\notin\{0,1\}$ with $\operatorname{Re}\lambda\le\sigma$. For instance $\sigma=m/N$. If
\begin{equation}\label{eq:walsh}
\operatorname{Re}\frac{a-\zeta}{\zeta_j-\zeta}\le\sigma\qquad\text{for every other critical point }\zeta_j,
\end{equation}
then $|D_\zeta(a)|>1$. In particular \eqref{eq:dual} holds at $a$ with $c=\zeta$. For two critical points, condition \eqref{eq:walsh} with $\sigma=m/N$ is exactly the half-plane of Theorem~\ref{thm:full}.

More generally, put $u_j=(\zeta_j-a)/(\zeta_j-\zeta)$ and $K_{m,s}=\{\xi\ne0:|X_{m,s}(1-\xi)|\le1\}$. If some closed disk or closed half-plane $C$ contains every $u_j$ and is disjoint from $K_{m,s}$, then $|D_\zeta(a)|>1$.
\end{theorem}

\begin{proof}
Put $u_j=1/q_j=1-(a-\zeta)/(\zeta_j-\zeta)$, which is finite and nonzero because $a$ is not a critical point. Condition \eqref{eq:walsh} says that every $u_j$ lies in the closed half-plane $\Pi=\{\operatorname{Re}u\ge1-\sigma\}$, which is disjoint from $K_{m,s}$ by the choice of $\sigma$. Thus it suffices to prove the general statement with $C=\Pi$. Suppose $D_\zeta(a)=w$ with $|w|\le1$. Multiplying \eqref{eq:Dsym} by $u_1\cdots u_s$ gives
\[
F(u_1,\dots,u_s)=\sum_{h=0}^s\frac{e_{s-h}(u)}{\binom Nh}-w\,e_s(u)=0 .
\]
The polynomial $F$ is symmetric and of degree at most one in each variable, and $C$ is convex, so no condition on the degree of $F$ is needed. By the Grace--Walsh--Szeg\H{o} coincidence theorem \cite{RahmanSchmeisser,COSW} there is $\xi\in C$ with $F(\xi,\dots,\xi)=0$. If $\xi=0$, then $F(0,\dots,0)=1/\binom Ns\ne0$. Thus $\xi\ne0$ and $\sum_h\binom sh\binom Nh^{-1}\xi^{-h}=w$, that is, $X_{m,s}(1-\xi)=w$ with $|w|\le1$, so $\xi\in K_{m,s}$, a contradiction. (The point $\xi=1$ is not in $K_{m,s}$, since $X_{m,s}(0)=n/(m+1)>1$.)
\end{proof}

The argument is the coincidence-theorem reduction used for small degrees in \cite{HKK6,HKK7,Besevic8}; the new input is Theorem~\ref{thm:full}, which gives an explicit sufficient region in every degree. Larger admissible $\sigma$ give larger regions.

\begin{proposition}\label{prop:sigma}
(a) $\sigma^*(m,1)=1+\frac1{2N}$, and $|X_{m,1}|>1$ exactly on $\operatorname{Re}\lambda<1+\frac1{2N}$, $\lambda\notin\{0,1\}$.
(b) $\sigma^*(m,2)=1-\frac1{N(N-1)}$, and $|X_{m,2}|>1$ on $\operatorname{Re}\lambda\le1-\frac1{N(N-1)}$, $\lambda\ne0$.
(c) For every $s\ge1$, $\sigma^*(m,s)\le1-\frac{s-1}{N-1}+\frac s{2N}$, with equality for $s=1,2$.
(d) For $s=3$ and $m\ge6$, $\sigma^*(m,3)=1-\frac{N+3}{2N(N-1)}$, the bound in (c), and $|X_{m,3}|>1$ on $\operatorname{Re}\lambda\le\sigma^*$, $\lambda\ne0$. For $1\le m\le5$, $\sigma^*(m,3)=1-p_N$, where $p_N$ is the unique positive root of
\[
\begin{aligned}R_N(p)={}&3(N+2)+12(N-1)p-6(N-1)(N^2-4N+1)p^2\\ &-8N(N-1)^2(N-2)p^3-4N^2(N-1)^2(N-2)p^4,\end{aligned}
\]
and $\sigma^*(m,3)$ is attained at a finite point with $|X_{m,3}|=1$. The values are $0.691330$, $0.795551$, $0.848735$, $0.880629$, $0.901735$ for $m=1,\dots,5$.
\end{proposition}

\begin{proof}
Put $\mu=1-\lambda=p+iy$ and $v=1/\mu$. (a) $X=1+v/N$, and $|\mu|^2(|X|^2-1)=2p/N+1/N^2$, which is positive exactly when $p>-\frac1{2N}$. (b) With $\alpha=2/N$ and $\beta=2/(N(N-1))$, $X=1+\alpha v+\beta v^2$ and
\[
|\mu|^4(|X|^2-1)=2\alpha p^3+(\alpha^2+2\beta)p^2+2\alpha\beta p+\beta^2+(2\alpha p+\alpha^2-2\beta)y^2 .
\]
Since $\alpha^2-2\beta=-\alpha\beta$, the coefficient of $y^2$ is $\alpha(2p-\beta)$, which is nonnegative for $p\ge\beta/2=1/(N(N-1))$; the other terms are then positive. For $p<\beta/2$ the expression is negative for large $y$. (c) For $|y|\to\infty$ at fixed $p$, the same expansion for general $s$ gives $|\mu|^4(|X|^2-1)=y^2\,(2\alpha p+\alpha^2-2\beta)+O(|y|)$ with $\alpha=s/N$ and $\beta=\binom s2/\binom N2$, which is negative for large $|y|$ when $p<(2\beta-\alpha^2)/(2\alpha)=\frac{s-1}{N-1}-\frac s{2N}$.

(d) Put $D=N(N-1)(N-2)$, $T(\mu)=D\mu^3+3(N-1)(N-2)\mu^2+6(N-2)\mu+6=D\mu^3X_{m,3}$, and $V=y^2$ (written $Y$ in the scripts). Then $|X|\le1$ exactly when $G=|T(\mu)|^2-D^2|\mu|^6\le0$, and $G=a_2V^2+a_1V+a_0$ with
\[
\begin{aligned}a_2&=3(N-1)(N-2)^2\big(2N(N-1)p-(N+3)\big),\\ a_1&=6(N-2)b(p),\qquad a_0=\big(T(p)-Dp^3\big)\big(T(p)+Dp^3\big),\end{aligned}
\]
$b(p)=-6-12(N-1)p+3(N-1)^2(N-2)p^2+2N(N-1)^2(N-2)p^3$, and $a_1^2-4a_0a_2=144N(N-2)^2R_N(p)$ (exact symbolic computation, \texttt{sig3.py}). For $p>0$, $a_0>0$. Put $p_a=\frac{N+3}{2N(N-1)}$, the root of $a_2$. For $p<p_a$ the set $G\le0$ contains all large $V$. For $p>p_a$, the set meets $V\ge0$ exactly when $a_1<0$ and $R_N(p)\ge0$. By Descartes' rule, $b$ and $R_N$ each have one positive root, $p_1$ and $p_N$. A direct computation gives $4N^2(N-1)\,b(p_a)=4N^2(N-9)(N+1)$. If $N\ge9$, then $b\ge0$ on $[p_a,\infty)$, so the set is empty for $p\ge p_a$ (at $p=p_a$, $G=a_1V+a_0>0$), and $\sigma^*=1-p_a$. If $N\le8$, then $p_1>p_a$; since $a_1^2-4a_0a_2$ equals $a_1^2>0$ at $p_a$ and $-4a_0a_2<0$ at $p_1$, $p_a<p_N<p_1$, and the largest $p$ with $G\le0$ for some $V\ge0$ is $p_N$, reached at $V=-a_1/(2a_2)>0$.
\end{proof}

For $s\ge4$ the threshold behaves as for $s=3$ and $m\le5$.

\begin{proposition}\label{prop:sigma2}
Let $m,s\ge1$ and $N=m+s$.
\begin{enumerate}
\item[(a)] $|X_{m,s}(\lambda)|>1$ for all $\lambda\ne0$ with $\operatorname{Re}\lambda\le\frac mN+\frac1{3N(s+1)}$. Hence $\sigma^*(m,s)\ge\frac mN+\frac1{3N(s+1)}$.
\item[(b)] If $s\ge4$, then $\sigma^*(m,s)<1-\frac{s-1}{N-1}+\frac s{2N}$, the bound in Proposition~\ref{prop:sigma}(c), and $|X_{m,s}(\lambda)|=1$ at some $\lambda$ with $\operatorname{Re}\lambda=\sigma^*(m,s)$. In particular, $\sigma=\sigma^*(m,s)$ is not admissible in Theorem~\ref{thm:walsh}.
\end{enumerate}
\end{proposition}

\begin{proof}
(a) Write $X_{m,s}(\lambda)=F(Z)$ with $Z=q/(1-\lambda)$ and $q=s/N$, as in Section~\ref{sec:full}, and put $e=1/(3s(s+1))$. If $\operatorname{Re}\lambda\le\frac mN+qe$, then $z=q/(1-\lambda+qe)$ lies in the disk $\operatorname{Re}z\ge|z|^2$, and $Z=z/(1-ez)$. Since $|z|\le1$, $|Z-z|\le e|z|^2/(1-e)$, and on the segment from $z$ to $Z$ the derivative satisfies $|F'|\le\sum_{j=1}^sj(1-e)^{1-j}\le\frac12s(s+1)(1-e)^{1-s}$, because $0\le u_j\le1$. Hence $|F(Z)-F(z)|\le\frac16(1-e)^{-s}|z|^2\le\frac15|z|^2$, since $(1-e)^s\ge1-se\ge\frac56$. Theorem~\ref{thm:sharp} gives $|F(z)|\ge(1+|z|^2)^{1/2}\ge1+(\sqrt2-1)|z|^2$, so $|F(Z)|>1$.

(b) Put $\mu=1-\lambda=p+iy$, $R=|\mu|$, and $b_j=\binom sj/\binom Nj$, so that $X=\sum_{j=0}^sb_j\mu^{-j}$. Substituting $y^2=R^2-p^2$ writes $|X|^2-1$ as a finite sum $\sum_{e\ge1}c_e(p)R^{-2e}$ with polynomial coefficients. Here $c_1(p)=2b_1(p-p_0)$ with $p_0=\frac{s-1}{N-1}-\frac s{2N}$, and an exact computation gives
\[
c_2(p_0)=4b_2p_0^2-6b_3p_0+2b_4+2b_1b_2p_0-2b_1b_3+b_2^2=-\frac{sm(N+1)(s-1)\big(N(s-4)+3s\big)}{N^2(N-3)(N-2)(N-1)^3}<0 .
\]
For small $\delta>0$, on the line $p=p_0+\delta$ take $R^{-2}=4b_1\delta/|c_2(p_0)|$. Then $R^2(|X|^2-1)=2b_1\delta-4b_1\delta(1+o(1))+O(\delta^2)<0$, so $|X|<1$ at a point with $\operatorname{Re}\lambda=1-p_0-\delta$. Hence $\sigma^*<1-p_0$. Fix such a $\delta$. On $p_0+\frac\delta2\le p\le\frac sN$ we have $c_1\ge b_1\delta$, so $|X|>1$ for $R\ge R_0$; for $p\ge\frac sN$, $|X|>1$ by Theorem~\ref{thm:full}; and $|X|\to\infty$ as $\mu\to0$. So $\{|X|\le1,\ p\ge p_0+\frac\delta2\}$ is compact and nonempty. At a point of this set with the largest $p$ we have $|X|=1$ by continuity, and $\operatorname{Re}\lambda=1-p=\sigma^*$ there.
\end{proof}

For $s=3$ the factor $N(s-4)+3s=9-N$ changes sign at $N=9$, which is the boundary $m=6$ in Proposition~\ref{prop:sigma}(d). Our numerical estimates of $\sigma^*$ include $\sigma^*(3,3)\approx0.8487$, $\sigma^*(2,5)\approx0.6234$, $\sigma^*(10,10)\approx0.7053$, $\sigma^*(5,20)\approx0.3477$, and $\sigma^*(40,40)\approx0.6038$, against $m/N=0.5,0.286,0.5,0.2,0.5$. In the balanced case the estimates suggest that $N(\sigma^*-m/N)$ grows like a constant times $\sqrt N$. In random configurations with three to five complex critical points, the criterion \eqref{eq:walsh} covered about $67\%$ of the sampled base points with $\sigma=m/N$, about $94\%$ with the numerical $\sigma^*$ reduced by $10^{-3}$, and about $97\%$ together with the disk form of Theorem~\ref{thm:walsh} (\texttt{cover2.py}, \texttt{disk\_cover.py}).

\begin{example}[Coverage can fail]\label{ex:heptagon}
Let $P'(z)=1-z^7$ and $a=0$. Here $D_\zeta(0)=7$ for every critical point $\zeta$, so every critical point serves. Nevertheless the general criterion of Theorem~\ref{thm:walsh} applies to none of them. By rotation it suffices to take $\zeta=1$. Then $m=1$, $s=6$, and the six points $u_j=1/(1-\omega^{-j})$, with $\omega=e^{2\pi i/7}$, are $\frac12\pm\frac i2\cot\frac{j\pi}7$, $j=1,2,3$. Their convex hull is the segment from $\frac12-\frac i2\cot\frac\pi7$ to $\frac12+\frac i2\cot\frac\pi7$, which contains $\xi=\frac12+\frac{2i}3$ because $\cot\frac\pi7>\frac43$. An exact computation gives
\[
\big|X_{1,6}(1-\xi)\big|^2=\Big|\sum_{h=0}^6\frac{7-h}7\,\xi^{-h}\Big|^2=\frac{5769289633}{11962890625}<1,
\]
so $\xi\in K_{1,6}$, and every closed disk or half-plane that contains the $u_j$ meets $K_{1,6}$.
\end{example}

\subsection*{The inflection-strip rule for collinear critical points}
Suppose all critical points are real after an affine change of variable, with distinct values $\zeta_1<\dots<\zeta_d$, $d\ge2$, and multiplicities $m_1,\dots,m_d$. On each gap $(\zeta_i,\zeta_{i+1})$ the function $P''/P'=\sum_jm_j/(x-\zeta_j)$ decreases from $+\infty$ to $-\infty$, so $P''$ has exactly one zero $c_i$ there. Put $c_0=-\infty$ and $c_d=+\infty$. For $d=2$, $c_1=m_1/N$ in the coordinates of Theorem~\ref{thm:full}, and that theorem says that $\zeta_i$ serves on the strip $c_{i-1}\le\operatorname{Re}a\le c_i$.

\begin{conjecture}[Inflection-strip rule]\label{conj:strip}
For every polynomial with at least two distinct critical points, all real, and every $i$, $|D_{\zeta_i}(a)|>1$ for all noncritical $a$ with $c_{i-1}\le\operatorname{Re}a\le c_i$.
\end{conjecture}

The strips cover the plane, so Conjecture~\ref{conj:strip} implies the dual conjecture for every polynomial whose critical points lie on a line. We have not found the rule, or the collinear case of the dual conjecture, in the literature: the results for real critical points that we found place the base point on the same line, and the collinear results of Hinkkanen and Kayumov \cite{HinkkanenKayumov} concern Smale's problem. A natural pairwise version, with $\zeta_i$ assigned when $\operatorname{Re}\big((a-\zeta_i)/(\zeta_j-\zeta_i)\big)\le m_i/(m_i+m_j)$ for all $j\ne i$, is false: for the real critical points $-1.474,-0.142,0.261,0.347$ with multiplicities $5,3,4,5$ and $a=-0.6436+0.6158i$, the pairwise rule assigns $\zeta_1$, but $|D_{\zeta_1}(a)|=0.980$ (the other three critical points serve there, and $a$ lies outside the inflection strip of $\zeta_1$). Conjecture~\ref{conj:strip} was tested at $404{,}850$ random points of random configurations with three to five sites and multiplicities up to six, with no failure (\texttt{inflect.py}).

\begin{theorem}[Reduction to the boundary]\label{thm:stripred}
Fix $n$ and a bound on the number of distinct sites. If $|D_{\zeta_i}|>1$ on the boundary lines $\operatorname{Re}a=c_{i-1}$ and $\operatorname{Re}a=c_i$ for every configuration of degree $n$ with at most that many sites, then Conjecture~\ref{conj:strip} holds for those configurations.
\end{theorem}

\begin{proof}
Translate a boundary $c_i$ to $0$ and scale so that $\zeta_i=-1$. Then $P'(t)/P'(0)=\prod_{j=1}^N(1+b_jt)$ with $b_j\le1$, $\max b_j=1$, $\sum b_j=0$, and $b_j\ne0$; conversely every such list arises. Let $p(t)=\int_{-1}^tP'(v)\,dv/P'(0)$. The hypothesis on the boundary says that $p$ has no zeros on the imaginary axis. Move the $M$ positive entries linearly to $1$ and the $K=N-M$ negative ones linearly to $-M/K$. The sum stays zero, no entry changes sign, equal entries stay equal, and the number of sites does not increase, so the hypothesis applies throughout, and the number of zeros of $p$ in $\operatorname{Re}t<0$ stays constant. At the end $P'$ has two sites, $p$ has a zero of order $M+1$ at $-1$, and, by \eqref{eq:abel} in the variable of Theorem~\ref{thm:full}, no other zero in $\operatorname{Re}t<0$. Hence $P-P(\zeta_i)$ has exactly $m_i+1+L$ zeros to the left of the line $\operatorname{Re}a=c_i$, where $L$ counts the critical points to the left of $\zeta_i$, and, by reflection, exactly $m_i+1+R$ zeros to the right of $\operatorname{Re}a=c_{i-1}$. Since there are $n=m_i+L+R+1$ zeros in all and none on the two lines, exactly $m_i+1$ lie in the strip, all at $\zeta_i$. For an exterior strip the count at the infinite end is simply $n$. At $\zeta_i$ the quotient $D_{\zeta_i}$ extends with value $n/(m_i+1)$. Thus $1/D_{\zeta_i}$ is holomorphic in the strip, tends to $1$ at infinity, and has modulus below $1$ on the boundary; the maximum principle on truncated strips gives $|D_{\zeta_i}|>1$ inside.
\end{proof}

\begin{theorem}[Cases of the inflection-strip rule]\label{thm:strippartial}
Conjecture~\ref{conj:strip} holds in each of the following cases.
\begin{enumerate}
\item[(a)] Real base points and points $a=x+iy$ in the strip for which the sum of $\arctan(|y|/|\zeta_j-x|)$ over other critical points, counted with multiplicity, is at most $\pi/2$.
\item[(b)] Base points in the strip with $|\operatorname{Im}a|\ge\frac5N\sum_j|\zeta_j-\zeta_i|$, when $N\ge6$.
\item[(c)] The assigned critical point has multiplicity $m_i\ge N-4$, in every degree; or $m_i=N-5$ and $N\ge19$; or $m_i=N-6$ and $N\ge218$.
\item[(d)] Every configuration of degree $n\le9$.
\item[(e)] Every configuration with three distinct critical points and degree $n\le46$.
\end{enumerate}
\end{theorem}

\begin{proof}
Write $a=x+iy$, $d_j=(\zeta_j-\zeta_i)/(\zeta_j-x)$, and $q_j=d_j/(1-iy/(\zeta_j-x))$ as in \eqref{eq:Dsym}. No critical point lies between $\zeta_i$ and $x$, so $d_j>0$, and $\sum_jd_j=N-(x-\zeta_i)P''(x)/P'(x)\le N$ in the strip. At $x=\zeta_i$ this formula is understood by continuity, with sum $N-m_i$. Also $\operatorname{Re}q_j=|q_j|^2/d_j$. Put $\rho=\frac1N\sum|q_j|$, $A=\frac1N\sum\operatorname{Re}q_j$, and $E_h=e_h(q)/\binom Nh$. Cauchy--Schwarz gives $0<\rho^2\le A\le\rho\le1$, and Maclaurin's inequality applied to $|q_j|$ gives $|E_h|\le\rho^h$.

(a) The argument of $q_j$ is $\pm\arctan(|y|/|\zeta_j-x|)$, so every product in $e_h(q)$ has argument in $[-\frac\pi2,\frac\pi2]$ and nonnegative real part; with $\operatorname{Re}E_1=A>0$, this bound gives $\operatorname{Re}D_{\zeta_i}>1$. For real $a$ every factor $t+(1-t)q_j$ in \eqref{eq:Dsym} is at least $t$, which gives the first statement directly.

(b) The hypothesis gives $\rho\le\frac15$. Write $E_1=A+ib$. Expanding $e_2$ and discarding nonnegative terms gives $\operatorname{Re}E_2\ge-Nb^2/(N-1)\ge-\frac65b^2$. If $b^2\le\frac35\rho^2$, then $\operatorname{Re}D-1\ge\rho^2\big(1-\frac{18}{25}-\frac\rho{1-\rho}\big)>0$. Otherwise $|1+E_1|-(1+A)=b^2/(|1+E_1|+1+A)$; now $|1+E_1|^2>(1+\rho^2)^2+3\rho^2/5>(1+5\rho^2/4)^2$ since $\rho\le1/5$. Thus $|1+E_1|>1+\frac54\rho^2$, while $|\sum_{h\ge2}E_h|\le\rho^2/(1-\rho)\le\frac54\rho^2$.

(c) Here $s=N-m_i\le6$. Maclaurin's inequality on the $s$ nonzero entries gives $|E_h|\le C_h\rho^h$ with $C_h=\binom sh(N/s)^h/\binom Nh$, and, with $B=\frac1N\sum|\operatorname{Im}q_j|$, $\operatorname{Re}E_2\ge-C_2B^2$ and $A^2+B^2\le\rho^2$. The expression $A-C_2B^2\ge A-C_2(\rho^2-A^2)$ increases with $A$, so its minimum over $A\ge\rho^2$ is at $A=\rho^2$, and
\[
\operatorname{Re}D-1\ge\rho^2\Big(1-C_2(1-\rho^2)-\sum_{h=3}^sC_h\rho^{h-2}\Big).
\]
Each $C_h=\binom sh\frac{h!}{s^h}\prod_{i<h}\frac N{N-i}$ decreases with $N$, so the bracket increases with $N$. In exact rational arithmetic, the bracket is positive on $[0,1]$ for $s\le4$ and $N\ge8$, for $s=5$ and $N=19$, and for $s=6$ and $N=218$ (\texttt{small\_s2.py}); the cases $N\le8$ are in (d). (The bracket has negative values for $s=5$, $N=18$, for $s=6$, $N=217$, and for every $N$ when $s\ge7$, so the method stops there.)

(d), (e) By Theorem~\ref{thm:stripred} it suffices to prove $H(V)=n^2|p(i\sqrt V)|^2-(1+V)|f(i\sqrt V)|^2>0$ for $V=y^2\ge0$ ($Y$ in the scripts), with $f=P'/P'(0)$ and $p$ as in its proof. For (d), the entries $b_j$ are parametrized by nonnegative spacing variables (successive differences of the ordered positive and negative entries, rescaled so that the sum is zero), and $H$, multiplied by a power of $\operatorname{lcm}(1,\dots,n)$ and of the spacing normalizations, becomes a polynomial in the spacing variables whose coefficients are polynomials in $V$. For all $28$ sign patterns with $2\le N\le8$, each of the $866{,}992$ coefficient polynomials is certified nonnegative on $[0,\infty)$, by its coefficients or by exact recursive subdivision. The coefficient of the pure power of the last spacing variables is a positive multiple of the two-site boundary expression, positive by Theorem~\ref{thm:full}. This positivity gives strictness, also on faces where sites merge. For (e), two charts in one spacing variable $X>0$ cover the two signs of the middle entry. All $8{,}120$ charts for $3\le N\le30$ are certified the same way; $39$ of them need one split of the $X$-axis, with an exact endpoint check. The $14{,}840$ charts for $31\le N\le42$ are certified likewise, $93$ of them after a split with its own endpoint check (\texttt{extend2.py}). The $5{,}420$ charts for $43\le N\le45$ are certified in the same way, $36$ of them after a split (\texttt{tri.cpp} in GMP, and \texttt{extend2.py} again). All arithmetic is in integers.

For clarity, the spacing parametrization in \texttt{allstrip.py} uses $M$ positive and $K$ negative entries. For nonnegative spacings $p_i$ ($0\le i<M$) and $q_j$ ($0\le j<K$), set $p_0=q_0=1$ and put
\[
 B=\sum p_i,\qquad T=\sum(i+1)p_i,\qquad U=\sum(j+1)q_j.
\]
The positive entries are $\sum_{i\ge h}p_i/B$ and the negative entries are $-T\sum_{j\ge h}q_j/(BU)$, with indices starting at zero. Ordering each sign by decreasing magnitude gives these parameters by successive differences, normalizing the first difference on each side to one. Ties at the largest magnitude follow by taking limits in the homogeneous formula. For strictness on a face use the monomial obtained by taking only the last spacing on each side. Both last spacings are positive since there are no zero entries. The coefficient of this monomial is a positive multiple of the two-site expression. The squared norm has degree at most $2N$ in each group of spacings after denominators are cleared.

For three sites with multiplicities $k,j,m$ in increasing order of the distinct $b$ values, the normalized triples are
\[
 \frac{(-m-(m+j)X,kX,k(1+X))}{k(1+X)},\qquad
 \frac{(-m(1+X),-mX,k+(k+j)X)}{k+(k+j)X},\quad X>0.
\]
All three entries of a triple have the displayed common denominator. These formulas impose zero sum and allow the middle entry to vary through its full range on either side of zero. In the integer encoding the sum of absolute coefficients of a cleared linear factor in the two variables is at most $4N$. Thus each coefficient of the cleared difference is bounded by $(n^2+2)L^2(4N)^{2N}$, where $L=\operatorname{lcm}(1,\dots,n)$. The signed radix in \texttt{fasttri.py} is more than twice this bound.

For a coefficient polynomial $A$ of padded degree $d$, the substitutions $A(1+2t)$ and $(1+2t)^d A(1/(1+2t))$ cover the positive axis for $t\ge0$. A successful finite tree proves nonnegativity. For a split of the spacing variable at $1/r$, the two charts use $X=(1+t)/r$ and $X=1/(r(1+t))$, with $V$ in the latter replaced by $(1+t)^2V$. Positive factors clear denominators. In either chart the coefficient at $t=0$ is positive by the separate endpoint test. In unsplit charts the constant spacing term is the two-site case. This two-site term supplies strictness for all $V\ge0$.
\end{proof}

The certificates cannot use positivity of the coefficients of $H$ in $V$ alone: for $f(t)=(1+t)(1-t/6)^6$ the coefficient of $V^3$ is $-83461/11337408$, although $H>0$. On a boundary, put $d_j=1-b_j$; then $d_j\ge0$, $\min d_j=0$, $\sum d_j=N$, and $q_j=d_j/(1+iy(1-d_j))$, and Conjecture~\ref{conj:strip} is equivalent to $\big|\sum_hE_h(q)\big|>1$ for all such $d$ with $d_j\ne1$ and all real $y\ne0$. Theorem~\ref{thm:strippartial} covers small and large $|y|$ and small $s$; what is missing is control of the cancellation among products with different phases at intermediate heights.

\begin{remark}[Jensen polynomials of the Riemann $\Xi$-function]\label{rem:jensen}
A natural family with real critical points comes from number theory. Following \cite{GORZ}, define $\gamma(j)$ by $8\xi(\frac12+z)=\sum_{j\ge0}\gamma(j)z^{2j}/j!$, where $\xi$ is the Riemann $\xi$-function, and let $J^{d,n}(X)=\sum_{j=0}^d\binom dj\gamma(n+j)X^j$ be the associated Jensen polynomials. P\'olya proved that the Riemann hypothesis is equivalent to their hyperbolicity for all $d$ and $n$, and Griffin, Ono, Rolen, and Zagier proved this hyperbolicity for $1\le d\le8$ and every $n\ge0$ \cite{GORZ}. By Rolle's theorem a real-rooted polynomial has real critical points, so Theorem~\ref{thm:strippartial}(d) gives: \emph{for every $n\ge0$ and $2\le d\le8$, if $J^{d,n}$ has at least two distinct critical points, then $J^{d,n}$ satisfies the inflection-strip rule.} If $J^{d,n}$ has only one, then $D\equiv1$, and \eqref{eq:dual} holds with equality. For $d\in\{10,12,\dots,20\}$ and $n\in\{0,5,20\}$ (except $d=18,20$ with $n=20$, not resolved in double precision) the computed critical points were real within tolerance, and Conjecture~\ref{conj:strip} held at $4000$ sampled base points each; the smallest sampled $|D|$ was $1.000068$ (\texttt{jensen\_strip.py}). This computation has no bearing on the Riemann hypothesis itself.
\end{remark}

\section{Position rules fail}\label{sec:rules}

For two critical points, neither the nearer nor the farther critical point always serves.
\begin{enumerate}
\item With $f(v)=v(1-v)$ ($n=3$) and base point $\lambda=-3$, the quotients are exactly $|A|=3/8$ and $|B|=5/18<1/3$. The farther critical point $1$ fails, and the nearer one serves.
\item For $(m,k)=(1,6)$ ($n=8$) and $\lambda=0.45+0.7i$, the nearer critical point $0$ gives $0.1182<1/8$, and the farther one gives $0.1378$.
\end{enumerate}
Theorem~\ref{thm:full} replaces distance by a half-plane rule. Jatar and Ng \cite{JatarNg} make the same point with a degree-$9$ polynomial that has two critical points.

\bigskip
\begin{center}\textsc{Part II. Smale's mean value constant}\end{center}

\section{The segment principle}\label{sec:segment}

\begin{theorem}[Segment principle]\label{thm:segment}
Fix $m,k\ge1$.
\begin{enumerate}
\item[(a)] On $q\in(0,\infty)$, $A$ increases strictly from $\frac1{m+1}$ to $\infty$, and $B$ decreases strictly from $\infty$ to $\frac1{k+1}$. The two functions cross at a unique $q_c$. Put $K(m,k)=A(q_c)=B(q_c)$. Then
\[
K(m,k)=\max_{q>0}\min(A,B)=\min_{q>0}\max(A,B)>\max\Big(\frac1{m+1},\frac1{k+1}\Big).
\]
\item[(b)] For every polynomial with critical multiplicities $(m,k)$ and every noncritical base point, $\mathcal S\le K(m,k)$. Equality holds exactly at the point $\lambda_c=q_c/(1+q_c)$ of the open segment.
\item[(c)] $K(m,k)=\beta_0/f(\lambda_c)=m!\,k!/\big(n!\,\lambda_c^m(1-\lambda_c)^k\big)$, and $K(m,k)=K(k,m)$.
\item[(d)] $\lambda_c$ is the unique fixed point in $(0,1)$ of the beta distribution function $F_{m,k}(\lambda)=\beta_0^{-1}\int_0^\lambda f$, and $K(m,k)=1/p_{m,k}(\lambda_c)$, where $p_{m,k}=f/\beta_0$ is the Beta$(m+1,k+1)$ density.
\end{enumerate}
\end{theorem}

\begin{proof}
(a) follows from \eqref{eq:segment}. The value $A(0^+)=\omega_{m,0}=\frac1{m+1}$, and similarly $B(\infty)=\frac1{k+1}$. For two continuous functions of opposite strict monotonicity, $\max\min$ and $\min\max$ both equal the crossing value, which strictly exceeds $A(0^+)$ and $B(\infty)$.

(b) Put $Q=|w|=1/|\lambda|$ and $R=|w'|=1/|1-\lambda|$. Define $a(R)=\int_0^1t^m(t+(1-t)R)^kdt$ and $b(Q)=\int_0^1s^k(s+(1-s)Q)^mds$. Both functions are strictly increasing, and by the triangle inequality in \eqref{eq:AB}, $|A|\le a(R)$ and $|B|\le b(Q)$. The first inequality is strict unless $w'$ is a positive real number, and the second unless $w$ is.

If $|\lambda|\ge1$, then $Q\le1$ and $\mathcal S\le|B|\le b(1)=\frac1{k+1}<K$. If $|1-\lambda|\ge1$, then $R\le1$ and $\mathcal S\le|A|\le a(1)=\frac1{m+1}<K$.

Otherwise $Q,R>1$. Since $|\lambda|+|1-\lambda|\ge1$, that is, $\frac1Q+\frac1R\ge1$, we have $Q\le Q^*:=R/(R-1)$, with equality exactly when $\lambda\in(0,1)$. Put $\lambda_0=1-\frac1R\in(0,1)$. Then $1/\lambda_0=Q^*$ and $1/(1-\lambda_0)=R$, so that $A(\lambda_0)=a(R)$ and $B(\lambda_0)=b(Q^*)$. Hence
\[
\mathcal S\le\min\big(a(R),b(Q)\big)\le\min\big(a(R),b(Q^*)\big)=\min\big(A(\lambda_0),B(\lambda_0)\big)\le K(m,k).
\]
If $\lambda\notin(0,1)$, then $w'$ is not positive real (in the lens a real $\lambda$ lies in $(0,1)$, since $|\lambda|<1$ and $|1-\lambda|<1$), so $|A|<a(R)$, and $Q<Q^*$, so $|B|\le b(Q)<b(Q^*)$. Hence $\mathcal S=\min(|A|,|B|)<\min(a(R),b(Q^*))\le K$. On the segment, $\mathcal S=\min(A,B)$, with equality exactly at $q_c$.

(c) At $\lambda_c$, $A=B=K$, and \eqref{eq:beta0} gives $K=\beta_0/f(\lambda_c)$. The substitution $v\mapsto1-v$ exchanges $(m,k)$.

(d) For $\lambda\in(0,1)$, $\lambda f(\lambda)A=\beta_0F_{m,k}(\lambda)$ and $(1-\lambda)f(\lambda)B=\beta_0(1-F_{m,k}(\lambda))$. So $A=B$ if and only if $F_{m,k}(\lambda)/\lambda=(1-F_{m,k}(\lambda))/(1-\lambda)$, that is, $F_{m,k}(\lambda)=\lambda$.
\end{proof}

\begin{figure}[t]
\centering
\includegraphics[width=0.78\textwidth]{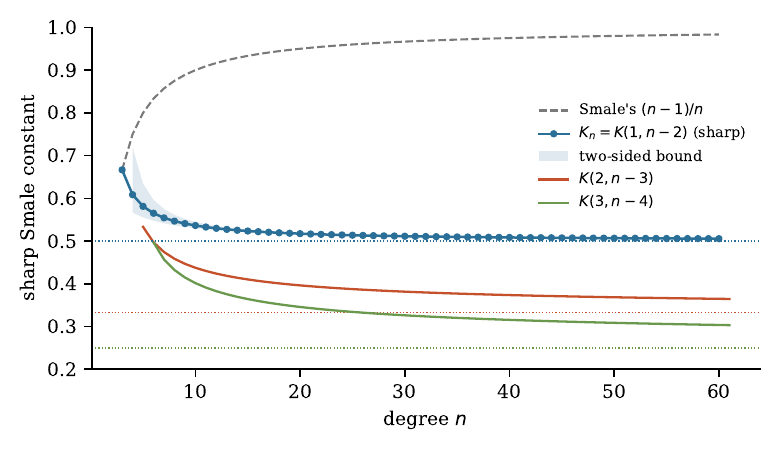}
\caption{Sharp constants for polynomials with two critical points. Shown are $K_n=K(1,n-2)$ (the maximum over splits, Theorem~\ref{thm:all}) with the bounds of Theorem~\ref{thm:simple}, Smale's $(n-1)/n$, and $K(2,n-3)$ and $K(3,n-4)$ with their limits $\frac13$ and $\frac14$ (Proposition~\ref{prop:fixedm}).}
\label{fig:constants}
\end{figure}

\section{One simple critical point}\label{sec:simple}

\begin{theorem}\label{thm:simple}
Let $n\ge3$ and $K_n=K(1,n-2)$. The equation $(1+q)^n=1+(n+1)q+nq^2$ has a unique positive root $q_n$, and
\[
K_n=\frac{1+nq_n}{n(n-1)q_n}.
\]
In particular $K_3=\frac23$ ($q_3=1$) and $K_4=\frac{11+\sqrt{13}}{24}=0.6085646\ldots$ ($q_4=\frac{\sqrt{13}-3}2$). For $n\ge4$,
\[
\frac12+\frac1{3(n+1)}\ \le\ K_n\ \le\ \frac12+\frac1{3(n-2)}+\frac{0.21}{(n-2)^2}.
\]
\end{theorem}

\begin{proof}
With $m=1$ and $k=n-2$, \eqref{eq:segment} sums to (equivalently, substitute $u=1-t$ in \eqref{eq:AB})
\[
A(q)=\int_0^1(1-u)(1+uq)^{n-2}du=\frac{(1+q)^n-1-nq}{n(n-1)q^2},\qquad B(q)=\frac1{n-1}+\frac1{n(n-1)q}=\frac{1+nq}{n(n-1)q}.
\]
The crossing $A=B$ is the stated equation. The function $g(q)=(1+q)^n-1-(n+1)q-nq^2$ has $g(0)=0$, $g'(0)=-1$, and $g''(q)=n(n-1)(1+q)^{n-2}-2n$, which is positive for $q>0$ when $n\ge3$. So $g$ is convex and has exactly one positive root. For $n=4$, $g(q)=q(q+1)(q^2+3q-1)$.

For the bounds, put $k=n-2$ and use $K=\min\max(A,B)=\max\min(A,B)$. At $q_u=2/k^2$,
\[
B(q_u)=\frac12+\frac{2-k}{2(k+1)(k+2)}\le\frac12,\qquad A(q_u)=\frac12+\frac1{3k}+\sum_{j\ge2}\binom kj\frac{q_u^j}{(j+1)(j+2)}\le\frac12+\frac1{3k}+\frac{0.21}{k^2},
\]
because the tail is at most $\frac{4}{k^2}\sum_{j\ge2}\frac1{j!(j+1)(j+2)}\le\frac{0.2065}{k^2}$ for $k\ge2$. At $q_l=2/(k(k+3))$,
\[
B(q_l)=\frac12+\frac1{k+2},\qquad A(q_l)\ge\frac12+\frac{kq_l}6=\frac12+\frac1{3(k+3)},
\]
so $K_n\ge\min(A(q_l),B(q_l))\ge\frac12+\frac1{3(n+1)}$.
\end{proof}

Hence $K_n=\frac12+\frac1{3n}+O(n^{-2})$, and $K_n$ decreases strictly (Figure~\ref{fig:constants}).

\begin{theorem}[Monotonicity]\label{thm:mono}
For every $n\ge3$, $K_{n+1}<K_n$.
\end{theorem}

\begin{proof}
Write $A_n(q)=\int_0^1(1-u)(1+uq)^{n-2}du$ and $B_n(q)=(1+nq)/(n(n-1)q)$, so that $K_n=A_n(q_n)=B_n(q_n)$, with $A_n$ increasing and $B_n$ decreasing. Put $q^*=\frac{n-1}{n+1}\cdot\frac{q_n}{1+q_n}$. Then $(n+1)q^*=(n-1)q_n/(1+q_n)$, and a direct substitution gives $B_{n+1}(q^*)=B_n(q_n)=K_n$. For $u\in(0,1]$, using $y/(1+y)<\log(1+y)<y$ for $y>0$ and $(n-1)^2\le(n+1)(n-2)$ for $n\ge3$,
\[
(n-1)\log(1+uq^*)<(n-1)uq^*=\frac{(n-1)^2}{n+1}\cdot\frac{uq_n}{1+q_n}\le(n-2)\frac{uq_n}{1+uq_n}<(n-2)\log(1+uq_n).
\]
Hence $(1+uq^*)^{n-1}<(1+uq_n)^{n-2}$, and integrating against $1-u$ gives $A_{n+1}(q^*)<A_n(q_n)=K_n=B_{n+1}(q^*)$. By the opposite monotonicity of $A_{n+1}$ and $B_{n+1}$, $q_{n+1}>q^*$, and therefore $K_{n+1}=B_{n+1}(q_{n+1})<B_{n+1}(q^*)=K_n$.
\end{proof}

\section{All splits}\label{sec:all}

Put $E(m)=\int_0^1(te^{1-t})^m\,dt=m!\,\big(e^m-\sum_{i\le m}m^i/i!\big)/m^{m+1}$. Since $0\le te^{1-t}\le1$, $E$ decreases: $E(1)=e-2$, $E(2)=(e^2-5)/4\approx 0.5973$, $E(3)\approx 0.5249$, and $E(4)\approx 0.4750$.

\begin{theorem}\label{thm:all}
For every $n\ge3$, $\max_{1\le m\le n-2}K(m,n-1-m)=K_n$. The maximum is attained only for $m\in\{1,n-2\}$. Moreover $K(m,k)<\frac12$ whenever $m,k\ge2$ and $n\ge6$.
\end{theorem}

\begin{proof}
Let $m,k\ge2$; by symmetry we may assume $m\le k$. We use $K\le\max(A(q),B(q))$ for a suitable $q$.

\emph{Case $m\ge4$.} Take $q=m/k$, the peak of $f$. Since $(1+(1-t)m/k)^k\le e^{m(1-t)}$, we get $A(m/k)\le E(m)\le E(4)$, and in the same way $B(m/k)\le E(k)\le E(4)$. Thus $K\le E(4)<0.4750$.

\emph{Cases $m=2$, $k\ge4$, and $m=3$, $k\ge3$.} Take $q=c/k$ with $c=\frac43$ and $c=\frac83$ respectively. Since $(1+(1-t)q)^k\le e^{c(1-t)}$,
\[
A(q)\le I_m(c):=\int_0^1t^me^{c(1-t)}\,dt=\sum_{j\ge0}\frac{m!\,c^j}{(m+j+1)!}.
\]
For $j\ge1$ consecutive terms have ratio at most $c/(m+3)$, so bounding the tail from $j=1$ by its first term times $(1-c/(m+3))^{-1}$ gives $I_2(\frac43)\le\frac13+\frac5{33}=\frac{16}{33}$ and $I_3(\frac83)\le\frac14+\frac6{25}=\frac{49}{100}$. For $B$, multiply $1-2B(c/k)$ by $\prod_{i=1}^{m+1}(k+i)$. Direct expansion gives, with $t=k-4$ and $t=k-3$ respectively,
\[
t^3+\tfrac{43}4t^2+30t+6,\qquad t^4+\tfrac{1975}{128}t^3+\tfrac{10159}{128}t^2+\tfrac{17741}{128}t+\tfrac{1677}{128},
\]
which are positive for $t\ge0$. So $\max(A,B)<\frac12$.

\emph{The pairs $(2,3)$ and $(2,2)$.} For $(2,3)$ take $q=\frac8{15}$: then $A=\frac{25193}{50625}$ and $B=\frac{127}{256}$, both below $\frac12$. For $(2,2)$, Proposition~\ref{prop:balanced}(a) gives $K(2,2)=\frac8{15}$, and $n=5$.

So $K(m,k)<\frac12$ for $m,k\ge2$ except $K(2,2)=\frac8{15}$, and $\frac12<K_n$ by Theorem~\ref{thm:simple}, while $\frac8{15}<K_5=0.5813\ldots$ by the closed form. These comparisons prove both statements. An independent exact check (\texttt{smale\_cert2.py}, \texttt{smale\_half.py}) brackets every comparison for $5\le n\le60$: rational $q$ near the crossing for $(m,k)$ gives the upper bound $\max(A,B)$ for $K(m,k)$, a separate rational $q$ near the crossing for $(1,n-2)$ gives the lower bound $\min(A,B)$ for $K_n$, and the smallest gap is about $0.048$, at $(n,m)=(5,2)$.
\end{proof}

\begin{corollary}[Smale's bound for two critical points]\label{cor:smale}
Let $P$ be a complex polynomial of degree $n\ge3$ with exactly two distinct critical points, and let $a$ be a noncritical point. Then some critical point $c$ satisfies \eqref{eq:smale} with $K=K_n$, and this constant is sharp. In particular:
\begin{enumerate}
\item[(i)] $K=\frac23$ works in every degree, with equality only for $n=3$ and $a$ the midpoint of the critical points;
\item[(ii)] for $n\ge4$, $K=(11+\sqrt{13})/24<0.6086$ works, with equality only for $n=4$, the simple critical point normalized to $0$ and the double one to $1$, and $a$ at $\lambda_c=q_4/(1+q_4)$;
\item[(iii)] Smale's original bound $(n-1)/n$ holds, strictly for $n\ge4$;
\item[(iv)] the sharp constant $K_n$ tends to $\frac12$, with $n(K_n-\frac12)\to\frac13$.
\end{enumerate}
\end{corollary}

\begin{proof}
Combine Theorems~\ref{thm:segment}, \ref{thm:simple}, and \ref{thm:all}. For (i) and (ii), $K_n<K_4<K_3$ for $n\ge5$ by Theorem~\ref{thm:mono}, and by Theorem~\ref{thm:all} every other split in degree $n$ is below $K_n$.
\end{proof}

For cubics, (i) is classical: every cubic with distinct critical points belongs to the class, and the bound $\frac23=(n-1)/n$ is Smale's conjecture for $n=3$ \cite{Tischler}. For every base point, (i) and (iii) also follow directly from \cite[Theorem~1.2]{HinkkanenKayumov}: after translating the base point to $0$, the two critical points lie on two rays from $0$. The results here concern the segment principle, the exact constants, the sharp behavior in higher degree, and the location of the extremal base point. We have not found $K_4=(11+\sqrt{13})/24$ in the literature.

\begin{proposition}\label{prop:fixedm}
For fixed $m\ge1$, $K(m,k)\to\frac1{m+1}$ as $k\to\infty$.
\end{proposition}

\begin{proof}
The lower bound $K(m,k)>\frac1{m+1}$ is Theorem~\ref{thm:segment}(a). For $c>0$ take $q=c/k$. Then $A\le\int_0^1t^me^{c(1-t)}dt$, and, using $k^jk!/(k+j+1)!\le1/(k+1)$, we get $B\le\frac1{k+1}\sum_{j\le m}\binom mjj!\,c^{-j}\to0$. Hence $\limsup_kK(m,k)\le\int_0^1t^me^{c(1-t)}dt$ for every $c>0$. Let $c\to0$.
\end{proof}

Balanced splits behave quite differently. Let $\Phi_{\mathcal N}(t)=(2\pi)^{-1/2}\int_{-\infty}^te^{-u^2/2}du$ be the standard normal distribution function and $\varphi(t)=(2\pi)^{-1/2}e^{-t^2/2}$ its density.

\begin{proposition}[Balanced splits]\label{prop:balanced}
\begin{enumerate}
\item[(a)] $K(m,m)=4^m\,m!^2/(2m+1)!$, so $K(4,4)=\frac{128}{315}$, and $K(m,m)\sim\sqrt{\pi/(2n)}$.
\item[(b)] If $m,k\to\infty$ with $k/N\to\mu\in(0,1)$, then
\[
K(m,k)=\sqrt{\frac{2\pi\mu(1-\mu)}{N}}\;\exp\Big(\tfrac12\big[\Phi_{\mathcal N}^{-1}(\mu)\big]^2\Big)\,(1+o(1)),
\]
and $\lambda_c=\frac mN-\Phi_{\mathcal N}^{-1}(\mu)\sqrt{\mu(1-\mu)/N}+o(N^{-1/2})$.
\end{enumerate}
\end{proposition}

\begin{proof}
(a) By symmetry $F_{m,m}(\frac12)=\frac12$, so $\lambda_c=\frac12$ by Theorem~\ref{thm:segment}(d), and $K=\beta_0/f(\frac12)=4^mm!^2/(2m+1)!$. Stirling's formula gives the asymptotic.

(b) Put $v_*=m/N$ and $\sigma_*=\sqrt{v_*(1-v_*)/N}$. By Stirling's formula and a Taylor expansion of $\log f$ about its maximum $v_*$ (Laplace's method), $\sigma_*p_{m,k}(v_*+t\sigma_*)\to\varphi(t)$ and $F_{m,k}(v_*+t\sigma_*)\to\Phi_{\mathcal N}(t)$, uniformly for $t$ in compact sets. Let $g_N(t)=F_{m,k}(v_*+t\sigma_*)-(v_*+t\sigma_*)$. Choose $M$ with $\Phi_{\mathcal N}(-M)<1-\mu<\Phi_{\mathcal N}(M)$. For large $N$, $g_N(-M)<0<g_N(M)$, so $g_N$ has a zero in $(-M,M)$, and by Theorem~\ref{thm:segment}(d), this zero is $t_N=(\lambda_c-v_*)/\sigma_*$. Uniform convergence and the strict monotonicity of $\Phi_{\mathcal N}$ give $t_N\to t_c=\Phi_{\mathcal N}^{-1}(1-\mu)=-\Phi_{\mathcal N}^{-1}(\mu)$. Hence $K(m,k)=1/p_{m,k}(\lambda_c)=\sigma_*/(\varphi(t_c)+o(1))$, which is the stated formula.
\end{proof}

The leading constant $g(\mu)=\sqrt{2\pi\mu(1-\mu)}\,e^{\frac12[\Phi_{\mathcal N}^{-1}(\mu)]^2}$ is symmetric about $\mu=\frac12$ and tends to $\infty$ at both ends. At $\mu=\frac12$, the function $g$ equals $\sqrt{\pi/2}$, and this value is the global minimum. Indeed, with $t=\Phi_{\mathcal N}^{-1}(\mu)$, $2\log g=\log(2\pi)+\psi(t)$ with $\psi(t)=\log\Phi_{\mathcal N}(t)+\log(1-\Phi_{\mathcal N}(t))+t^2$. For a standard normal $Z$, $(\log\Phi_{\mathcal N})''(t)=\mathrm{Var}(Z\mid Z\le t)-1$ and $(\log(1-\Phi_{\mathcal N}))''(t)=\mathrm{Var}(Z\mid Z\ge t)-1$, so $\psi''(t)=\mathrm{Var}(Z\mid Z\le t)+\mathrm{Var}(Z\mid Z\ge t)>0$. Thus $\psi$ is strictly convex and even, and its only minimum is at $t=0$, that is, $\mu=\frac12$. The following next-order approximation is suggested by a formal expansion with $\mu=k/N$ and is tested in \texttt{balanced2.py}.
\[
K(m,k)=g(\mu)N^{-1/2}\Big(1+\frac{c_1(\mu)}{\sqrt N}+O(N^{-1})\Big),\qquad c_1(\mu)=t^2g(\mu)+\frac{2(1-2\mu)\,t}{3\sqrt{\mu(1-\mu)}},
\]
with $\mu=k/N$; the two terms come from the shift of the fixed point $\lambda_c$ and from the skewness of the beta law. At $N=10^6$ the observed correction agrees with $c_1(\mu)$ to within about $0.001$ for $\mu=0.1$ and $0.3$.

\section{More critical points}\label{sec:more}

Let $S_p(n)$ be the supremum of $\mathcal S=\min_c|P(c)-P(a)|/(|c-a||P'(a)|)$ over polynomials of degree $n$ with exactly $p$ distinct critical points and over noncritical base points $a$, and let $M_p$ be the sharp Smale constant in degree $p$. Then $M_2=\frac12$, $M_3=\frac23$, and $M_4=\frac34$ \cite{Tischler}, and $S_2(n)=K_n$.

\begin{theorem}\label{thm:Sp}
For $p\ge2$ and $n\ge p+1$, $S_p(n)\ge M_p$.
\end{theorem}

\begin{proof}
Let $Q$ have degree $p$, simple critical points $\zeta_1,\dots,\zeta_{p-1}$, $Q(0)=0$, $Q'(0)=1$, and $\mathcal S(Q)>M_p-\varepsilon$; such $Q$ exist because $\mathcal S$ depends continuously on the critical points and the polynomials with simple critical points are dense. For $R>\max|\zeta_i|$ let $P_R'=Q'\,(1-z/R)^{n-p}$, $P_R(0)=0$. Then $P_R$ has exactly the $p$ critical points $\zeta_1,\dots,\zeta_{p-1},R$, and $P_R'\to Q'$ uniformly on compact sets, so the ratios at the $\zeta_i$ tend to those of $Q$. At $R$, the ratio is $|\int_0^1Q'(Rt)(1-t)^{n-p}dt|\sim|\alpha|R^{p-1}\int_0^1t^{p-1}(1-t)^{n-p}dt\to\infty$, where $\alpha\ne0$ is the leading coefficient of $Q'$. Hence $S_p(n)\ge M_p-\varepsilon$.
\end{proof}

For $p=2$, this theorem gives $K_n\ge\frac12$, and Theorems~\ref{thm:simple} and \ref{thm:mono} show that this bound is sharp in the limit: $K_n$ decreases to $M_2$. The extremal configuration of Theorem~\ref{thm:simple} has exactly the shape of the proof, with the base point at distance about $2/n^2$ from the simple critical point and the multiple one far away in relative terms. For $p=3$ we estimated $S_3(n)$ numerically, maximizing over the two free critical points (one fixed at $1$) from many starting points. For $n\le8$ the best split found is $(n-3,1,1)$, and for larger $n$ we computed that split:
\begin{center}\footnotesize\setlength{\tabcolsep}{3pt}
\begin{tabular}{@{}c|cccccccccccc@{}}
$n$ & $4$ & $5$ & $6$ & $7$ & $8$ & $10$ & $16$ & $20$ & $30$ & $40$ & $80$ & $120$\\\hline
estimate & $0.7500$ & $0.7211$ & $0.7081$ & $0.7005$ & $0.6953$ & $0.6887$ & $0.6797$ & $0.6770$ & $0.6734$ & $0.6717$ & $0.6691$ & $0.6683$
\end{tabular}
\end{center}
These values are below $(n-1)/n$ for $n\ge5$ and decrease toward $\frac23$. The two simple critical points form a nearly conjugate pair close to the base point.

The approach to $\frac23$ can be made explicit.

\begin{theorem}\label{thm:S3}
As $n\to\infty$, $S_3(n)\ge\frac23+\frac{47}{240\,n}+\frac{98719}{537600\,n^2}+O(n^{-3})$.
\end{theorem}

\begin{proof}
Put $m=n-3$, $h=m^{-1/2}$, $\alpha=\sqrt3\,h\,(1-\frac{487}{320}h^2)$, $R=m/\alpha$, $\theta=\frac\pi2+\epsilon$ with $\epsilon=\frac7{12}\alpha$, and
\[
P'(z)=(1-ze^{-i\theta})(1-ze^{i\theta})(1-z/R)^m,\qquad P(0)=0,
\]
so that $P$ has the conjugate simple critical points $e^{\pm i\theta}$ and the critical point $R$ of multiplicity $m$, with base point $0$. At $c=e^{i\theta}$ the ratio is $|\int_0^1(1-t)(1-te^{2i\theta})(1-te^{i\theta}/R)^m\,dt|$. Expand $(1-te^{i\theta}/R)^m=1-\alpha te^{i\theta}+\frac12\alpha^2(1-\frac1m)t^2e^{2i\theta}+O(\alpha^3)$ uniformly on $[0,1]$, and use $e^{i\theta}=-\epsilon+i+O(\epsilon^2)$, $e^{2i\theta}=-1-2i\epsilon+2\epsilon^2+O(\epsilon^3)$. The terms of order $0$, $1$, and $2$ in $\alpha$ are $\frac23+\frac i3\epsilon-\frac13\epsilon^2$, $\alpha(\frac5{12}\epsilon-\frac i4)$, and $-\frac1{15}\alpha^2$, up to $O(\alpha^3)$. Taking the modulus with $\epsilon=\frac7{12}\alpha$ gives $\frac23+\frac{47}{720}\alpha^2+O(\alpha^3)$. To go further, note that the ratio is $|I(h)|$ for an integral $I(h)$ that is analytic in $h$ near $0$, because $m\log(1-te^{i\theta}/R)=h^{-2}\log(1-te^{i\theta}\alpha h^2)$. Replacing $h$ by $-h$ replaces $\alpha$, $\epsilon$, and $e^{i\theta}$ by $-\alpha$, $-\epsilon$, and $-\overline{e^{i\theta}}$, so the integrand becomes its complex conjugate, and $|I|$ is even in $h$. An exact expansion in rational arithmetic gives
\[
|I(h)|=\tfrac23+\tfrac{47}{240}h^2-\tfrac{217121}{537600}h^4+O(h^6).
\]
With $h^2=1/(n-3)=1/n+3/n^2+O(n^{-3})$ this expansion gives the stated bound, since $\frac{141}{240}-\frac{217121}{537600}=\frac{98719}{537600}$. The conjugate point gives the same value. At $c=R$ the two conjugate factors of the integrand have positive product on $[0,1]$ and the remaining factor vanishes only at $t=1$, and direct beta integration gives the ratio
\[
J=\frac1{m+1}+\frac{2R\sin\epsilon}{(m+1)(m+2)}+\frac{2R^2}{(m+1)(m+2)(m+3)}=\tfrac23+\tfrac{47}{240}h^2+\tfrac{6117643}{1382400}h^4+O(h^6),
\]
which is larger for small $h$. So the minimum is attained at $e^{\pm i\theta}$.
\end{proof}

The tilt in the proof optimizes the quadratic term. Within the family of the proof (a conjugate pair of simple critical points on the unit circle and the multiple point on the positive axis), the expansion gives the ratio at $e^{i\theta}$ as $\frac23-\frac14\epsilon^2+\frac7{24}\alpha\epsilon-\frac{19}{960}\alpha^2+O((|\alpha|+|\epsilon|)^3)$, which is maximized at $\epsilon=\frac7{12}\alpha$ with value $\frac23+\frac{47}{720}\alpha^2$. This leading approximation increases with $\alpha$, while the ratio at $R$, $\frac{2R^2}{(m+1)(m+2)(m+3)}(1+O(\alpha))$, decreases; the two cross at $\alpha^2=\frac3m(1+O(m^{-1/2}))$, which gives the constant $\frac{47}{240}$. The bound is consistent with the numerical values: $\frac23+\frac{47}{240n}$ is $0.67156$, $0.66912$, and $0.66830$ at $n=40$, $80$, and $120$, against the estimates $0.6717$, $0.6691$, and $0.6683$ in the table. A local maximization over all four real parameters raises the value of the polynomial of the proof by $0.042/n^2$, $0.019/n^2$, $0.013/n^2$, $0.007/n^2$, and $0.005/n^2$ at $n=40$, $80$, $120$, $200$, and $300$ (\texttt{s3\_refine.py}). A local search gives no global bound, but the bound appears to be sharp to order $1/n$. The factor in $\alpha$ is chosen so that the terms in $h^2$ of $|I|$ and $J$ agree.

The proposed ray bound of Hinkkanen and Kayumov \cite{HinkkanenKayumov} would bound the smallest ratio by $q/(q+1)$ for critical points on $q$ rays from the base point. The cases $q=1,2$ are known. The assertion cannot hold for every $q$. Indeed, take a polynomial and base point for which every ratio exceeds $1$ \cite{AdamczewskiColbrook}. The critical points of that polynomial lie on finitely many rays from the base point. Also, if $M_p>1$, Theorem~\ref{thm:Sp} rules out $S_p(n)\le p/(p+1)$ for that $p$. The question $S_3(n)\le3/4$ is separate. Equality occurs at $n=4$ for $z+cz^4$ with $c\ne0$ and base point zero.

\begin{conjecture}\label{conj:Sp}
For each $p\ge2$, $S_p(n)$ decreases strictly in $n\ge p+1$ and tends to $M_p$. For $p=3$, $S_3(n)=\frac23+\frac{47}{240n}+O(n^{-2})$.
\end{conjecture}

The conjecture is proved here for $p=2$.

\section{Open problems}\label{sec:open}

\subsection*{The dual problem}

For two critical points the dual conjecture is settled by Theorem~\ref{thm:full}; a counterexample to Conjecture~\ref{conj:dual} would need at least three distinct critical points, and by Theorem~\ref{thm:walsh} its base point would violate \eqref{eq:walsh} for every critical point.

\begin{problem}
Prove the inflection-strip rule, Conjecture~\ref{conj:strip}. By Theorem~\ref{thm:stripred} it suffices to treat the boundary lines. By Theorem~\ref{thm:strippartial} only intermediate heights remain. A counterexample would require $n\ge10$ and $N-m_i\ge5$. For five or six other copies the respective limits are $N\le18$ and $N\le217$. With three sites one needs $n\ge47$. A proof would establish the dual inequality for all collinear configurations.
\end{problem}

\begin{problem}\label{prob:sigma}
Determine $\sigma^*(m,s)$ for $s\ge4$. Each value is algebraic, since after clearing denominators the condition defines a semialgebraic set over $\mathbb Q$, whose projection has algebraic endpoints by the Tarski--Seidenberg theorem, and by Proposition~\ref{prop:sigma2}, each value is attained at a point of contact at finite height. Proposition~\ref{prop:sigma2}(a) improves $m/N$ by an amount of order $1/(Ns)$, while the numerical values suggest a gain of order $N^{-1/2}$ in the balanced case. Each improvement enlarges the region of Theorem~\ref{thm:walsh}. By Example~\ref{ex:heptagon} the regions of Theorem~\ref{thm:walsh} need not cover the plane. For which configurations do they?
\end{problem}

Two questions about the two-point case remain.

\begin{problem}\label{prob:real}
Prove Conjecture~\ref{conj:fcontain}, or Conjecture~\ref{conj:two} to obtain a real-part rule. Theorem~\ref{thm:full} does not imply either. Both statements are proved for $k\le39$ and all $m$ (Theorem~\ref{thm:kall}), and in the limit $N\to\infty$ for every $k$ (Theorem~\ref{thm:limcontain}); passing from the limit to finite $N$ needs bounds uniform in $N$. Two asymptotic facts locate the difficulty. For fixed $k$, the barycentric line $\operatorname{Re}\lambda=m/N$ (that is, $\sigma=-k$), on which Theorem~\ref{thm:full} compares moduli, cannot serve for the real part of $Y$: an expansion gives $\operatorname{Re}\Phi_k(-k+iy)=-2k/y^4+O(y^{-5})<0$ for $k\ge4$, and the oscillating term makes this real part negative along a sequence for $k\le3$. In the balanced regime ($\alpha=m/N$ bounded away from $0$ and $1$), by contrast, the expansion below gives $\operatorname{Re}Y(\alpha+it)-1=\alpha(1-\alpha)/(Nt^2)+O(N^{-2})$ for fixed $t\ne0$. For the first assertion, integrate by parts at the two endpoints. The $s=0$ endpoint contributes $-2k/y^4$ to leading real order and the other endpoint contributes an oscillatory term of amplitude $k!e^k/|y|^{k+1}$. For the second, put $\lambda=\alpha+it$ and expand the series for $Y$ using
\[
 \frac{\binom mj}{\binom Nj}
 =\alpha^j\left(1-\frac{(1-\alpha)j(j-1)}{2\alpha N}
 +O((1+j)^4/N^2)\right)
\]
for $j\le N^{1/4}$. The omitted tail is exponentially small in $N^{1/4}$ since $|\alpha/\lambda|<1$ uniformly for fixed $t\ne0$. Summing the geometric series and its second derivative gives the stated real part.
\end{problem}

\begin{problem}\label{prob:margin}
Theorem~\ref{thm:sharp} gives the sharp uniform constant $\sqrt2-1$. Find the sharp constant for each fixed pair $(m,k)$, and the exact size of $\min_m\min_{|w|=\rho}\max(|X|,|Y|)-1$. Numerically, this quantity is about $\rho^2/(2n-4)$ for small $\rho$ and large $n$ (\texttt{slack.py}); for fixed $n$, Theorem~\ref{thm:local} gives the leading coefficient $(N+1)/(2N^2)$ as $\rho\to0$.
\end{problem}

\subsection*{Smale's problem}

The segment principle depends on the positivity of the coefficients in \eqref{eq:segment}, which holds because there are only two critical points. With three or more critical points the analogous quotients are integrals of products with complex factors, and the triangle-inequality comparison no longer collapses onto a single real configuration.

\begin{problem}
Prove the upper half of Conjecture~\ref{conj:Sp} for $p=3$: that Smale's constant for three distinct critical points is at most $\frac23+\frac{47}{240n}+O(n^{-2})$. The lower bound is Theorem~\ref{thm:S3}. The extremal configurations found numerically (one critical point of multiplicity $n-3$ and a nearly conjugate pair of simple critical points close to the base point) suggest a reduction like the segment principle to a two-parameter family, though the real triangle inequality of Theorem~\ref{thm:segment} will not suffice.
\end{problem}

\section{Checks}
\sloppy\label{sec:checks}
The ancillary files contain the source code and logs, with a README in each folder that maps scripts to results; Python assertions should be left enabled. Exact certificates use integers or rational numbers. Numerical searches give only the estimates quoted in the text. The certificates used in proofs are the following.
\begin{itemize}
\item Lemma~\ref{lem:contain3} and Theorem~\ref{thm:contain}: \texttt{k3contain.py} and \texttt{limcontain.py} (folder \texttt{part1\_dual}).
\item Theorem~\ref{thm:limcontain}: \texttt{limit.py} for $k\le168$, with \texttt{second.py}, \texttt{laplacian.py}, and \texttt{thmB\_mine.py} as independent constructions, and \texttt{checks.py} and \texttt{scalars.py} for the analytic constants (\texttt{full\_theorem}).
\item Theorems~\ref{thm:k10}, \ref{thm:k16}, and \ref{thm:kK}: \texttt{certify2.py} (\texttt{part1\_polya}), \texttt{certify\_int.py}, and \texttt{certify\_polya.py} with \texttt{polya\_all\_log.txt} (\texttt{open\_problems}); \texttt{direct.py} rechecks all three. Theorem~\ref{thm:kall}: \texttt{extend\_real.py} (\texttt{review3\_astra}).
\item Theorem~\ref{thm:sharp}: \texttt{sharp.py}, with \texttt{sharp\_small\_mine.py}, an independent check of the part for $k\le7$ (\texttt{review3\_astra}).
\item Proposition~\ref{prop:sigma}(d) and Theorem~\ref{thm:strippartial}(c): \texttt{sig3.py} and \texttt{small\_s2.py} (\texttt{beyond\_two}). Theorem~\ref{thm:strippartial}(d),(e): \texttt{allstrip.py}, \texttt{fasttri.py}, \texttt{extend.py}, \texttt{endpoints.py}, and \texttt{extend2.py} (\texttt{beyond\_two/astra\_certificates}), and \texttt{tri.cpp} (\texttt{review3\_astra}).
\item Proposition~\ref{prop:sigma2}(b), Example~\ref{ex:heptagon}, and Theorem~\ref{thm:S3}: \texttt{contact\_mine.py}, \texttt{heptagon\_mine.py}, and \texttt{s3\_exact\_mine.py} (\texttt{review3\_astra}).
\end{itemize}
Supplementary exact checks of Theorem~\ref{thm:all} are \texttt{smale\_cert2.py} and \texttt{smale\_half.py} (\texttt{part2\_smale}). The scripts stop with an error if any certificate fails.
The interval-arithmetic proofs of the line inequalities for $k=1,2,3$ (\texttt{cert\_k1.py}, \texttt{cert\_k2.py}, \texttt{cert\_k3.py}) are supplementary. Their shared module \texttt{iv.py} widens each floating-point operation outward by one unit in the last place, and the library values of $\exp$, $\sin$, and $\cos$ by four.

\section*{Acknowledgments}
This research received no external funding.

\emph{Use of artificial intelligence.} This paper builds on two preprints by the author \cite{ARD,Lawless02}. The research direction is the author's: he chose the dual mean value conjecture and Smale's mean value problem as the targets best suited to his work on factorial fractions and moving roots. The author then directed the successive extensions, asked whether the bounds could be rescaled (which led to Theorem~\ref{thm:line}), proposed combining the two studies into one paper on the strength of their shared formulas, and researched Laplace and Dirichlet integrals, which led to Section~\ref{sec:fpolya}. The author directed the work, including the use and cross-review of the AI systems below; reviewed the definitions, statements, and proofs; and takes responsibility for the content, including any errors. No AI system is listed as an author. Classical results are attributed in the text. Generative AI systems were used to develop proofs and computations, write the code for the exact, interval, and numerical checks, check the literature, and draft an early version of the text, which the author reviewed, revised, and finalized. The systems used were the OpenAI model GPT-6.3 Astra, the Google model Gemini~4 Neon, and the Anthropic model Claude Opus~5.5. Each system's reviews found errors and gaps in earlier versions, which are corrected here. The contributions of the three systems were cross-checked between systems, with independent code for several of the certificates, and verified by the author, by exact or numerical computation where possible.

\end{document}

%% file: pre.tex
\documentclass[11pt]{amsart}
\usepackage[margin=1.05in]{geometry}
\usepackage[T1]{fontenc}\usepackage{lmodern}
\usepackage{amsmath,amssymb,amsthm,booktabs}
\usepackage[colorlinks=true,linkcolor=blue,citecolor=blue,urlcolor=blue]{hyperref}
\usepackage{microtype}\usepackage{graphicx}
\newtheorem{theorem}{Theorem}[section]
\newtheorem{proposition}[theorem]{Proposition}
\newtheorem{corollary}[theorem]{Corollary}
\newtheorem{lemma}[theorem]{Lemma}
\newtheorem{conjecture}[theorem]{Conjecture}
\theoremstyle{definition}

\newtheorem{example}[theorem]{Example}
\newtheorem{remark}[theorem]{Remark}
\newtheorem{problem}{Open problem}
\numberwithin{equation}{section}
\newcommand{\E}{\mathbb E}